\documentclass[12pt,a4paper]{article}

\usepackage[utf8]{inputenc}
\usepackage[T1]{fontenc}

\usepackage{amsmath,amssymb,amsthm,mathrsfs}
\usepackage[margin=25mm]{geometry}
\usepackage{float}
\usepackage{xcolor}
\usepackage[unicode, colorlinks=true, linkcolor=blue, citecolor=blue, urlcolor=blue]{hyperref}

\theoremstyle{plain}
\newtheorem{theorem}{Theorem}
\newtheorem{lemma}{Lemma}
\newtheorem{corollary}{Corollary}

\theoremstyle{remark}

\newcommand{\LL}{\mathscr{L}}
\newcommand{\LLx}{\mathscr{L}_x}

\title{Improvement of the Asymptotic Formula in Waring's Problem with Almost Proportional Summands}
\author{Z.\,Kh.~Rakhmonov\thanks{A.~Juraev Institute of Mathematics, National Academy of Sciences of Tajikistan, Dushanbe, Tajikistan. E-mail: \texttt{zarullo-r@rambler.ru}, \texttt{zarullo.rakhmonov@gmail.com}.}
\and
F.\,Z.~Rakhmonov\thanks{A.~Juraev Institute of Mathematics, National Academy of Sciences of Tajikistan, Dushanbe, Tajikistan. E-mail: \texttt{rakhmonov.firuz@gmail.com}.}}
\date{}

\begin{document}

\maketitle

\begin{abstract}
For an arbitrary fixed degree $n \geqslant 3$, we establish a refined asymptotic formula for the number of representations of a sufficiently large natural number $N$ as a sum of $r$ summands, each of which is the $n$-th power of a natural number $x_i$ ($i = 1, \dots, r$) satisfying the almost-proportionality condition $|x_i^n - \mu_i N| \leqslant H$, where $\mu_1, \dots, \mu_r$ are fixed positive real numbers with $\mu_1 + \dots + \mu_r = 1$. The number of summands is reduced to values not exceeding $n^2 - n + 2[\sqrt{2n + 2}] - 1$. Furthermore, for all $n \geqslant 3$, the admissible range of the parameter $H$ is extended down to $N^{1 - \frac{1}{2n}}\LL^{c}$, $\LL = \ln N$, without a power factor $N^{\varepsilon}$, where the exponent $c$ depends linearly on $n$; this reaches the unimprovable boundary up to a logarithmic factor. The accuracy of the asymptotic formula is improved by isolating the next term in the expansion of the singular integral and strengthening the error bound up to a power saving. The proofs are carried out by the Hardy--Littlewood--Ramanujan circle method in the form of I.\,M.~Vinogradov's trigonometric sums, relying on a mean value theorem of exact order for short Weyl exponential sums and a new estimate for these sums on minor arcs.


\end{abstract}

\section{Introduction}

Waring's problem with almost proportional summands was first investigated by E.\,M.~Wright \cite{Wright-1933, Wright-1934}. Let $N$ be a sufficiently large natural number, let $n \geqslant 3$ be a fixed natural number, and let $\mu_1, \dots, \mu_r$ be fixed positive real numbers satisfying $\mu_1 + \dots + \mu_r = 1$. We consider the problem of establishing an asymptotic formula for the number of solutions $J_{n,r}(N, H)$ of the Diophantine equation
\begin{equation}\label{eq:1}
x_1^n + x_2^n + \dots + x_r^n = N, \qquad |x_i^n - \mu_i N| \leqslant H, \qquad i = 1, 2, \dots, r,
\end{equation}
in natural numbers $x_1, \dots, x_r$. E.\,M.~Wright~\cite{Wright-1933, Wright-1934} proved an asymptotic formula for $J_{n,r}(N, H)$ for $r \geqslant (n - 2)2^{n-1} + 5$ and $H \geqslant N^{1 - \theta(n, r) + \varepsilon}$ with the exponent, decaying exponentially in $n$, given by
\[
\theta(n, r) = \frac{1}{n}\min\!\left(
\frac{(r - 2^n)(2^{n-1} + 1)}{(nr + n - 2^n - 3)2^{n-1} + r},\;
\frac{r - (n - 2)2^{n-1} - 4}{r + 2^{n-1} - 4},\;
\frac{r - 2^{n-1}}{nr - 2^{n-1} + n - 1}
\right).
\]
On the other hand, as shown by E.\,M.~Wright~\cite{Wright-1937} and D.~Daemen~\cite{Daemen-2010-lower}, for every fixed natural number $r$ and any positive function $\varphi(N) \to 0$, there exist arbitrarily large integers $N$ that cannot be represented in the form~\eqref{eq:1} with $\mu_i = \frac{1}{r}$ and $H = N^{1 - \frac{1}{2n}}\varphi(N)$. Consequently, the exponent $\theta = \frac{1}{2n}$ in the condition $H \geqslant N^{1 - \theta}$ is unimprovable.

In 2010, D.~Daemen~\cite{Daemen-2010}, using I.\,M.~Vinogradov's mean value theorem and the method of binomial descent, established an asymptotic formula in the case of almost equal summands ($\mu_1 = \dots = \mu_r = \frac{1}{r}$) for $H \asymp N^{1 - \frac{1}{2n}}\LL^{r_{n-1}}$, $\LL = \ln N$, and $r \geqslant r_n$, where $r_2 = 9$, $r_3 = 19$, $r_4 = 49$, $r_5 = 113$, $r_6 = 243$, $r_7 = 417$, $r_8 = 675$, $r_9 = 1083$, $r_{10} = 1773$, while for $n > 10$,
\[
r_n = 2\left[\frac{5n^2}{3}\ln n + \frac{29n^2}{30}\ln\ln n + \frac{7n^2}{3}\ln\ln\ln n + C n^2\right] + 1.
\]

In the authors' previous paper~\cite{Rakhmonov-2024}, based on the behaviour of short Weyl exponential sums
\[
T_n(\alpha; x, y) = \sum_{x - y < m \leqslant x} e(\alpha m^n)
\]
on major arcs~\cite{RakhmonovZKh-2014, Rakhmonov-2024}, an estimate for these sums on minor arcs, and a generalization of Hua's lemma for their mean value, an asymptotic formula for~\eqref{eq:1} was established for $r = 2^n + 1$ and $H \geqslant N^{1 - \theta(n, r) + \varepsilon}$ with $\theta(n, r) = \frac{2}{(r + 1)(n^2 - n)}$ (for the case $n = 3$, see also~\cite{RakhmonovZKh-2023}). This sharpened Wright's result in the number of summands for all $n \geqslant 4$ and in the exponent $\theta$ for $n = 3$, and also improved upon Daemen's result in the number of summands for $3 \leqslant n \leqslant 10$.

The present paper continues the investigation~\cite{Rakhmonov-2024}. Using a mean value theorem of exact order for the short sums $T_n(\alpha; x, y)$ and an estimate for these sums on minor arcs, we refine and strengthen the results of~\cite{Daemen-2010, Rakhmonov-2024}: for $r \geqslant n(n+1) + 3$ and all $n \geqslant 3$, the asymptotic formula is established for $H \geqslant N^{1 - \frac{1}{2n}}\LL^{\frac{nA}{2}}$, corresponding to the limiting exponent $\theta = \frac{1}{2n}$ up to a power of the logarithm; for $r \geqslant n(n+1) + 1$ and $H \geqslant N^{1 - \frac{1}{2n} + \varepsilon}$, an error term with a power saving is obtained; and for all $n \geqslant 3$, the number of summands is reduced below $n(n+1) + 1$ with an explicit exponent $\theta_*(n, r)$ of power-type decay in $n$. Moreover, in the expansion of the singular integral we compute the correction term of order $H^2/N^2$, which provides a secondary main term in the range of $H$ where it exceeds the remainder.

Throughout the paper, $\mathfrak{S}(N)$ denotes the singular series of Waring's problem,
\[
\mathfrak{S}(N) = \sum_{q=1}^{\infty} \sum_{\substack{a=0 \\ (a,q)=1}}^{q-1} \frac{S^r(a, q)}{q^r} e\left(-\frac{aN}{q}\right),
\]
where $S(a, q) = \sum\limits_{k=1}^{q} e\left(\frac{a k^n}{q}\right)$, and $\gamma(r)$ denotes the constant from Lemma~\ref{lem:4}:
\[
\gamma(r) = \frac{1}{2^r (r - 1)!} \sum_{0 \leqslant j < r/2} (-1)^j C_r^j (r - 2j)^{r-1}.
\]

\begin{theorem}\label{thm:1}
Let $N$ be a sufficiently large natural number, let $n \geqslant 3$ and $r \geqslant n(n+1) + 3$ be fixed natural numbers, let $\mu_1, \dots, \mu_r$ be fixed positive real numbers satisfying $\mu_1 + \dots + \mu_r = 1$, and let $A > 0$ be an arbitrary fixed real number. Then, for
\[
N^{1 - \frac{1}{2n}} \LL^{\frac{nA}{2}} \leqslant H \leqslant N \LL^{-1},
\]
the number of solutions $J_{n,r}(N, H)$ of equation~\eqref{eq:1} satisfies the asymptotic formula
\begin{equation}\label{eq:2}
\begin{aligned}
J_{n,r}(N, H) &= \frac{2^r}{n^r} \left(\prod_{i=1}^{r} \mu_i^{-1 + \frac{1}{n}}\right) \mathfrak{S}(N) \frac{H^{r-1}}{N^{r - \frac{r}{n}}}
\left(\gamma(r) + \gamma_2(n, r)\frac{H^2}{N^2}\right) \\
&\quad + O\left(\frac{H^{r-1}}{N^{r - \frac{r}{n}}}\left(\frac{1}{\LL^{A}} + \frac{H^4}{N^4}\right)\right),
\end{aligned}
\end{equation}
where $\gamma_2(n, r) > 0$ is an explicit constant depending only on $n, r, \mu_1, \dots, \mu_r$, and the implied constant in the $O$-symbol depends on $n, r, A, \mu_1, \dots, \mu_r$.
\end{theorem}

To state the second part of the next theorem, we introduce for each $n \geqslant 3$ the quantity
\begin{equation}\label{eq:rmin}
r_{\min}(n) = n(n + 1) - \max\!\left(
\max_{\substack{2 \leqslant j \leqslant n \\ 2^j < n(n + 1)}} \frac{n(n + 1) - 2^j}{n - j + 1},\;\;
\max_{1 \leqslant t \leqslant n - 1} \frac{n(n + 1) - t(t + 1)}{n - t + 1}
\right)
\end{equation}
and denote by $\Gamma^*(n)$ the smallest number of summands guaranteeing the positivity of all local factors of the singular series $\mathfrak{S}(N)$ ($\Gamma^*(3) = 4$, $\Gamma^*(4) = 16$, and $\Gamma^*(n) \leqslant 4n$ for $n \geqslant 5$; see~\cite{Vaughan-1985}, Chapter~4). Set $r_*(n) = \max\!\bigl(\Gamma^*(n),\, [r_{\min}(n)] + 1\bigr)$. Direct computation yields
\begin{equation}\label{eq:3}
r_*(3) = 9,\;\; r_*(4) = 16,\;\; r_*(5) = 23,\;\; r_*(6) = 34,\;\; r_*(7) = 47,\;\; r_*(8) = 61,\;\; r_*(9) = 78
\end{equation}
for $3 \leqslant n \leqslant 9$, and the formula
\begin{equation}\label{eq:4}
r_*(n) = n^2 - n + 2[\sqrt{2n + 2}] - \rho(n)
\end{equation}
for $n \geqslant 10$, where $\rho(n) = 1$ if $2n + 2 \geqslant [\sqrt{2n + 2}]^2 + [\sqrt{2n + 2}]$, and $\rho(n) = 2$ otherwise (indeed, for $n \geqslant 10$ the maximum in~\eqref{eq:rmin} is attained on the second branch and $[r_{\min}(n)] + 1 \geqslant 4n \geqslant \Gamma^*(n)$, while the substitution $k = n - t + 1$ reduces $n(n + 1) - \frac{n(n + 1) - t(t + 1)}{n - t + 1}$ to $n^2 - n - 3 + k + \frac{2n + 2}{k}$, whose minimum over integers $k$ is attained at $k = s$ or $k = s + 1$, where $s = [\sqrt{2n + 2}]$). For every real number $r \in (r_{\min}(n),\, n(n + 1)]$, we define the explicit exponents
\begin{equation}\label{eq:theta-nr}
\begin{aligned}
\theta_{n, r} = \min\Biggl(&
\min_{\substack{2 \leqslant j \leqslant n \\ 2^j \leqslant r,\; 2^j < n(n + 1)}} \frac{n - 1}{n - (n - j + 1)\dfrac{n(n + 1) - r}{n(n + 1) - 2^j}}, \\
&\min_{\substack{1 \leqslant t \leqslant n - 1 \\ t(t + 1) < r}} \left(1 - \frac{1}{n} + \frac{n - t}{n}\cdot\frac{n(n + 1) - r}{r - t(t + 1)}\right)
\Biggr) < 1
\end{aligned}
\end{equation}
and
\begin{equation}\label{eq:theta-star}
\theta_*(n, r) = \frac{1 - \theta_{n, r}}{n} > 0
\end{equation}
(in particular, $\theta_*(n, n(n+1)) = \frac{1}{n^2}$ for all $n \geqslant 3$; $\theta_*(3, 9) = \frac{1}{27}$; $\theta_*(4, 16) = \frac{1}{40}$; $\theta_*(4, 17) = \frac{1}{28}$).

\begin{theorem}\label{thm:2}
Let $N$ be a sufficiently large natural number, let $n \geqslant 3$ be a fixed natural number, and let $\mu_1, \dots, \mu_r$ be fixed positive real numbers satisfying $\mu_1 + \dots + \mu_r = 1$. Then:
\begin{enumerate}
\item[{\rm 1)}] for any fixed natural number $r \geqslant n(n+1) + 1$, any fixed $0 < \varepsilon < \frac{1}{2n}$, and $N^{1 - \frac{1}{2n} + \varepsilon} \leqslant H \leqslant N\LL^{-1}$, formula~\eqref{eq:2} holds with $\LL^{-A}$ replaced by $N^{-\delta_0}$, where $\delta_0 = \frac{\varepsilon}{16 n^2 (n - 1)}$;
\item[{\rm 2)}] for each integer $r$ in the range $r_*(n) \leqslant r \leqslant n(n+1)$, where $r_*(n)$ is given by~\eqref{eq:rmin}--\eqref{eq:4}, and any fixed $0 < \varepsilon < \theta_*(n, r)$, where $\theta_*(n, r)$ is defined by~\eqref{eq:theta-nr}--\eqref{eq:theta-star}, the asymptotic formula~\eqref{eq:2} holds for $N^{1 - \theta_*(n,r) + \varepsilon} \leqslant H \leqslant N\LL^{-1}$ with $\LL^{-A}$ replaced by $N^{-\delta_0}$ for some constant $\delta_0 = \delta_0(n, r, \varepsilon) > 0$.
\end{enumerate}
\end{theorem}

Setting $\mu_1 = \dots = \mu_r = \frac{1}{r}$, we obtain the following corollary for Waring's problem with almost equal summands.

\begin{corollary}\label{cor:1}
Under the hypotheses of Theorem~\ref{thm:1} {\rm(}respectively, Theorem~\ref{thm:2}{\rm)}, the number of solutions $J_{n,r}(N, H)$ of the equation $x_1^n + \dots + x_r^n = N$ subject to $\left|x_i^n - \frac{N}{r}\right| \leqslant H$ {\rm(}$i = 1, \dots, r${\rm)} satisfies the asymptotic formula
\[
J_{n,r}(N, H) = \frac{2^r r^{r - \frac{r}{n}}}{n^r}\, \mathfrak{S}(N) \frac{H^{r-1}}{N^{r - \frac{r}{n}}}
\left(\gamma(r) + \gamma_2(n, r)\frac{H^2}{N^2}\right)
+ O\left(\frac{H^{r-1}}{N^{r - \frac{r}{n}}}\, R(N, H)\right),
\]
where $R(N, H) = \LL^{-A} + H^4/N^4$ under the hypotheses of Theorem~\ref{thm:1}, and $R(N, H) = N^{-\delta_0} + H^4/N^4$ under the hypotheses of Theorem~\ref{thm:2}.
\end{corollary}

Recall that by the aforementioned result of E.\,M.~Wright~\cite{Wright-1937} and D.~Daemen~\cite{Daemen-2010-lower}, the limiting value $\theta = \frac{1}{2n}$ cannot be improved. In~\cite{Wright-1933, Wright-1934} and~\cite{Rakhmonov-2024}, the exponent $\theta(n, r)$ decayed exponentially with $n$ (as $2^{-n} n^{-2}$). D.~Daemen~\cite{Daemen-2010}, in the case of almost equal summands ($\mu_i = \frac{1}{r}$), obtained an asymptotic formula with the limiting exponent $\theta = \frac{1}{2n}$ up to a logarithmic factor ($H \asymp N^{1-\frac{1}{2n}}\LL^{r_{n-1}}$), but with the number of summands of order $n^2\ln n$. In Theorem~\ref{thm:1}, the asymptotic formula is established for $H \geqslant N^{1-\frac{1}{2n}}\LL^{\frac{nA}{2}}$ without a power factor $N^{\varepsilon}$ and with a quadratic number of summands $r \geqslant n(n+1) + 3$ for all $n \geqslant 3$ and arbitrary fixed proportions $\mu_1, \dots, \mu_r$.

Compared with the result of E.\,M.~Wright~\cite{Wright-1933, Wright-1934} ($r = (n - 2)2^{n-1} + 5$) and the authors' earlier paper~\cite{Rakhmonov-2024} ($r = 2^n + 1$), exponential growth in the number of summands with $n$ is replaced by quadratic growth: $r = n(n+1) + 3$ in Theorem~\ref{thm:1} and $r = n(n+1) + 1$ in Theorem~\ref{thm:2}, part~1). Compared with D.~Daemen's result~\cite{Daemen-2010} ($r_n \sim \frac{10}{3}n^2\ln n$), the order of growth of the number of summands is reduced by a factor of $\frac{10}{3}\ln n$ (in particular, for $n = 10$ we have $r = 113$ versus $r_{10} = 1773$). Moreover, part~2) of Theorem~\ref{thm:2} lowers the number of summands below $n(n+1) + 1$ simultaneously for all $n \geqslant 3$ (including $r_*(3) = 9$ with $\theta_*(3, 9) = \frac{1}{27} > \frac{1}{30}$ and $r_*(4) = 16$ with $\theta_*(4, 16) = \frac{1}{40} > \frac{1}{108}$, matching~\cite{Rakhmonov-2024} in the number of summands for $n = 3$, strictly decreasing it for $n \geqslant 4$, and improving the exponent $\theta$ for the same number of summands for all $n \geqslant 3$ --- for $n \geqslant 5$ already by Theorem~\ref{thm:1} and Theorem~\ref{thm:2}, part~1) --- as well as at the smallest value $r = r_*(n)$ for all $n \neq 5$), while for $n \geqslant 5$ it yields the bound $r_*(n) \leqslant n^2 - n + 2[\sqrt{2n+2}] - 1$ with an explicit exponent $\theta_*(n, r)$ of power-type decay in $n$.

In contrast to~\cite{Rakhmonov-2024}, where the relative error term had the form $O(\LL^{-1})$, Theorems~\ref{thm:1} and~\ref{thm:2} explicitly isolate the correction term $\gamma_2(n, r)\frac{H^2}{N^2}$ in the expansion of the singular integral (which yields a secondary term in the asymptotics of $J_{n,r}(N, H)$ when $N\LL^{-A/2} = o(H)$ (for $A > 2$) in Theorem~\ref{thm:1} and when $N^{1 - \delta_0/2} = o(H)$ in Theorem~\ref{thm:2}, and enters the remainder for smaller $H$), while the error bound is strengthened to $O(\LL^{-A} + H^4/N^4)$ with an arbitrary fixed $A > 0$ (Theorem~\ref{thm:1}) and to $O(N^{-\delta_0} + H^4/N^4)$ with a power saving in the principal error term (Theorem~\ref{thm:2}).

A comparison of parameters is given in Table~\ref{tab:1}, numerical values for small degrees $n = 3, \dots, 10$ in Table~\ref{tab:2}, and values for large degrees $n = 20, 50, 100, 1000$ in Table~\ref{tab:3}.

\begin{table}[H]
\centering
\setlength{\tabcolsep}{4pt}
\renewcommand{\arraystretch}{1.25}
\begin{tabular}{|l||c|c|c|}
\hline
Reference & Number of summands $r$ & \begin{tabular}[c]{@{}c@{}}Lower bound\\ for $H$\end{tabular} & \begin{tabular}[c]{@{}c@{}}Error\\ term\end{tabular} \\ \hline\hline
E.\,M.~Wright~\cite{Wright-1933, Wright-1934} & $(n-2)2^{n-1} + 5$ & $N^{1 - \theta(n,r) + \varepsilon}$ & $o(1)$ \\ \hline
\begin{tabular}[c]{@{}l@{}}D.~Daemen~\cite{Daemen-2010}\\ ($\mu_i = \frac{1}{r}$)\end{tabular} & $\sim \frac{10}{3}n^2\ln n$ & $N^{1 - \frac{1}{2n}}\LL^{r_{n-1}}$ & $O(\LL^{-\delta})$ \\ \hline
\begin{tabular}[c]{@{}l@{}}Z.\,Kh.~Rakhmonov,\\ F.\,Z.~Rakhmonov~\cite{Rakhmonov-2024}\end{tabular} & $2^n + 1$ & $N^{1 - \theta(n,r) + \varepsilon}$ & $O(\LL^{-1})$ \\ \hline\hline
Theorem~\ref{thm:1} & $n(n+1) + 3$ & $N^{1 - \frac{1}{2n}}\LL^{\frac{nA}{2}}$ & $O(\LL^{-A} + \frac{H^4}{N^4})$ \\ \hline
Theorem~\ref{thm:2}, 1) & $n(n+1) + 1$ & $N^{1 - \frac{1}{2n} + \varepsilon}$ & $O(N^{-\delta_0} + \frac{H^4}{N^4})$ \\ \hline
\begin{tabular}[c]{@{}l@{}}Theorem~\ref{thm:2}, 2)\\ ($n \geqslant 3$)\end{tabular} & $r_*(n)$ by~\eqref{eq:3} and~\eqref{eq:4} & $N^{1 - \theta_*(n,r) + \varepsilon}$ & $O(N^{-\delta_0} + \frac{H^4}{N^4})$ \\ \hline
\end{tabular}
\caption{Comparison of the main results in the number of summands, the lower bound for $H$, and the error term.}
\label{tab:1}
\end{table}

\begin{table}[H]
\centering
\setlength{\tabcolsep}{3.5pt}
\renewcommand{\arraystretch}{1.25}
\begin{tabular}{|l||c|c|c|c|c|c|c|c|}
\hline
$n$ & $3$ & $4$ & $5$ & $6$ & $7$ & $8$ & $9$ & $10$ \\ \hline\hline
Wright~\cite{Wright-1933, Wright-1934}, $r$ & $9$ & $21$ & $53$ & $133$ & $325$ & $773$ & $1797$ & $4101$ \\ \hline
Daemen~\cite{Daemen-2010}, $r_n$ & $19$ & $49$ & $113$ & $243$ & $417$ & $675$ & $1083$ & $1773$ \\ \hline
Rakhmonov--Rakhmonov~\cite{Rakhmonov-2024}, $r$ & $9$ & $17$ & $33$ & $65$ & $129$ & $257$ & $513$ & $1025$ \\ \hline
Thm.~\ref{thm:1}, $r$ & $15$ & $23$ & $33$ & $45$ & $59$ & $75$ & $93$ & $113$ \\ \hline
Thm.~\ref{thm:2}, 1), $r$ & $13$ & $21$ & $31$ & $43$ & $57$ & $73$ & $91$ & $111$ \\ \hline
Thm.~\ref{thm:2}, 2), $r_*(n)$ & $9$ & $16$ & $23$ & $34$ & $47$ & $61$ & $78$ & $97$ \\ \hline\hline
Wright~\cite{Wright-1933, Wright-1934}, $\theta$ & $\frac{1}{51}$ & $\frac{1}{100}$ & $\frac{1}{325}$ & $\frac{1}{966}$ & $\frac{1}{2695}$ & $\frac{1}{7176}$ & $\frac{1}{18441}$ & $\frac{1}{46090}$ \\ \hline
Rakhmonov--Rakhmonov~\cite{Rakhmonov-2024}, $\theta$ & $\frac{1}{30}$ & $\frac{1}{108}$ & $\frac{1}{340}$ & $\frac{1}{990}$ & $\frac{1}{2730}$ & $\frac{1}{7224}$ & $\frac{1}{18504}$ & $\frac{1}{46170}$ \\ \hline
Thm.~\ref{thm:1}, \ref{thm:2}, 1), $\theta$ & $\frac{1}{6}$ & $\frac{1}{8}$ & $\frac{1}{10}$ & $\frac{1}{12}$ & $\frac{1}{14}$ & $\frac{1}{16}$ & $\frac{1}{18}$ & $\frac{1}{20}$ \\ \hline
Thm.~\ref{thm:2}, 2), $\theta_*(n, r_*)$ & $\frac{1}{27}$ & $\frac{1}{40}$ & $\frac{1}{445}$ & $\frac{1}{396}$ & $\frac{1}{427}$ & $\frac{1}{3144}$ & $\frac{1}{2673}$ & $\frac{3}{5500}$ \\ \hline
\end{tabular}
\caption{Comparison of the number of summands $r$ and the exponent $\theta$ for $n = 3, \dots, 10$ (in~\cite{Daemen-2010}, for $\mu_i = \frac{1}{r}$ one also has $\theta = \frac{1}{2n}$).}
\label{tab:2}
\end{table}

\begin{table}[H]
\centering
\setlength{\tabcolsep}{6pt}
\renewcommand{\arraystretch}{1.25}
\begin{tabular}{|l||c|c|c|c|}
\hline
$n$ & $20$ & $50$ & $100$ & $1000$ \\ \hline\hline
Wright~\cite{Wright-1933, Wright-1934}, $r$ & $9.44\cdot 10^{6}$ & $2.70\cdot 10^{16}$ & $6.21\cdot 10^{31}$ & $5.35\cdot 10^{303}$ \\ \hline
Daemen~\cite{Daemen-2010}, $r_n$ (leading term) & $\sim 3.99\cdot 10^{3}$ & $\sim 3.26\cdot 10^{4}$ & $\sim 1.54\cdot 10^{5}$ & $\sim 2.30\cdot 10^{7}$ \\ \hline
Rakhmonov--Rakhmonov~\cite{Rakhmonov-2024}, $r$ & $1.05\cdot 10^{6}$ & $1.13\cdot 10^{15}$ & $1.27\cdot 10^{30}$ & $1.07\cdot 10^{301}$ \\ \hline
Thm.~\ref{thm:1}, $r$ & $423$ & $2\,553$ & $10\,103$ & $1\,001\,003$ \\ \hline
Thm.~\ref{thm:2}, 1), $r$ & $421$ & $2\,551$ & $10\,101$ & $1\,001\,001$ \\ \hline
Thm.~\ref{thm:2}, 2), $r_*(n)$ & $391$ & $2\,468$ & $9\,926$ & $999\,087$ \\ \hline\hline
Wright~\cite{Wright-1933, Wright-1934}, $\theta$ & $5.02\cdot 10^{-9}$ & $7.25\cdot 10^{-19}$ & $1.59\cdot 10^{-34}$ & $1.87\cdot 10^{-307}$ \\ \hline
Rakhmonov--Rakhmonov~\cite{Rakhmonov-2024}, $\theta$ & $5.02\cdot 10^{-9}$ & $7.25\cdot 10^{-19}$ & $1.59\cdot 10^{-34}$ & $1.87\cdot 10^{-307}$ \\ \hline
Thm.~\ref{thm:1}, \ref{thm:2}, 1), $\theta$ & $\frac{1}{40}$ & $\frac{1}{100}$ & $\frac{1}{200}$ & $\frac{1}{2000}$ \\ \hline
Thm.~\ref{thm:2}, 2), $\theta_*(n, r_*)$ & $\frac{3}{30200}$ & $\frac{1}{233125}$ & $\frac{1}{2837500}$ & $2.73\cdot 10^{-10}$ \\ \hline
\end{tabular}
\caption{Comparison of the number of summands $r$ and the exponent $\theta$ for large degrees $n = 20, 50, 100, 1000$ (for~\cite{Daemen-2010}, the leading term $\frac{10}{3}n^2\ln n$ is shown; for $\mu_i = \frac{1}{r}$ one also has $\theta = \frac{1}{2n}$).}
\label{tab:3}
\end{table}

The proofs of Theorems~\ref{thm:1} and~\ref{thm:2} are carried out by the Hardy--Littlewood--Ramanujan circle method in the form of I.\,M.~Vinogradov's trigonometric sums. Set $\varkappa\tau = 1$, where the parameter $\tau$ satisfies
\begin{equation}\label{eq:tau-cond}
2(n - 1)n x^{n-2} y \leqslant \tau \leqslant C_0 x^{n-2} y
\end{equation}
for a fixed constant $C_0 \geqslant 2(n - 1)n$, and put $c_n = c_n(C_0) = \min\bigl(\frac{1}{4}, \frac{27}{128 n}, \frac{9 n(n - 1)}{32 \cdot 3^{n - 2} C_0}\bigr)$. For $1 \leqslant Q \leqslant c_n y$, we denote by $\mathfrak{M} = \mathfrak{M}(Q, \tau)$ the set of major arcs
\[
\mathfrak{M} = \bigcup_{1 \leqslant q \leqslant Q} \bigcup_{\substack{0 \leqslant a < q \\ (a, q) = 1}} \left[\frac{a}{q} - \frac{1}{q\tau},\; \frac{a}{q} + \frac{1}{q\tau}\right],
\]
by $\mathfrak{M}_1(Q) = \{\alpha \in \mathfrak{M}(Q, \tau) : |\alpha - a/q| \leqslant (2nq x^{n - 1})^{-1}\}$ their central part, and by $\mathfrak{m} = \mathfrak{m}(Q, \tau) = [-\varkappa, 1 - \varkappa) \setminus \mathfrak{M}$ the set of minor arcs. Set $D_n = n(n - 1) + 2$ and $\sigma_n = \frac{1}{n(n - 1)}$.

\begin{theorem}\label{thm:4}
Let $n \geqslant 3$ be a fixed natural number, $C_0 \geqslant 2(n - 1)n$, $x \geqslant 12$, $x^{\frac{1}{2}} \leqslant y \leqslant \frac{1}{2}x$, let $\tau$ satisfy~\eqref{eq:tau-cond}, and let $1 \leqslant Q \leqslant c_n y$. Then for every $\alpha \in \mathfrak{m}(Q, \tau)$ and any $\varepsilon > 0$,
\begin{equation}\label{eq:7}
|T_n(\alpha; x, y)| \ll y \ln(2y)\, Q^{-\frac{1}{D_n}}, \qquad
|T_n(\alpha; x, y)| \ll y^{1 + \varepsilon} Q^{-\sigma_n}.
\end{equation}
\end{theorem}

In applying the circle method to prove Theorems~\ref{thm:1} and~\ref{thm:2}, we use Theorem~\ref{thm:4} in the form of the following two corollaries.

\begin{corollary}\label{cor:2}
Under the hypotheses of Theorem~\ref{thm:4}, let $A > 0$ be an arbitrary fixed real number, $\LLx = \ln x$, and $\LLx^{D_n (A + 1)} \leqslant Q \leqslant c_n y$. Then
\[
\sup_{\alpha \in \mathfrak{m}} |T_n(\alpha; x, y)| \ll y \LLx^{-A}.
\]
\end{corollary}

\begin{corollary}\label{cor:3}
Under the hypotheses of Theorem~\ref{thm:4}, let $y^{\delta} \ll Q \leqslant c_n y$, where $0 < \delta \leqslant 1$. Then for any $\varepsilon > 0$,
\[
\sup_{\alpha \in \mathfrak{m}} |T_n(\alpha; x, y)| \ll y^{1 - \delta\sigma_n + \varepsilon}.
\]
\end{corollary}

\begin{theorem}\label{thm:3}
Let $n \geqslant 3$ be a fixed natural number, $x \geqslant 4$, and $x^{\frac{1}{2}} \leqslant y \leqslant \frac{1}{2}x$. Then:
\begin{enumerate}
\item[{\rm 1)}] for any $\varepsilon > 0$,
\begin{equation}\label{eq:5}
\int_0^1 |T_n(\alpha; x, y)|^{n(n+1)}\,d\alpha \ll x^{1 - n} y^{n(n+1) - 1 + \varepsilon},
\end{equation}
while for any real number $r \geqslant n(n+1) + 2$, the bound of exact order holds without the factor $y^{\varepsilon}$:
\begin{equation}\label{eq:6}
\int_0^1 |T_n(\alpha; x, y)|^{r}\,d\alpha \asymp x^{1 - n} y^{r - 1};
\end{equation}
\item[{\rm 2)}] for every real number $r \in (r_{\min}(n),\, n(n + 1)]$ and any $\delta > 0$, when $x^{\theta_{n, r} + \delta} \leqslant y \leqslant \frac{1}{2}x$ one has
\begin{equation}\label{eq:6b}
\int_0^1 |T_n(\alpha; x, y)|^{r}\,d\alpha \asymp x^{1 - n} y^{r - 1},
\end{equation}
and moreover, for $x \geqslant x_0(n, C_0, c_1)$, $c_1 y \leqslant Q \leqslant c_n y$ {\rm(}$0 < c_1 \leqslant c_n${\rm)}, and $\tau$ satisfying~\eqref{eq:tau-cond}, outside the central part $\mathfrak{M}_1(Q)$ of the major arcs the estimate with a power saving holds:
\begin{equation}\label{eq:6c}
\int_{[-\varkappa,\, 1 - \varkappa) \setminus \mathfrak{M}_1(Q)} |T_n(\alpha; x, y)|^{r}\,d\alpha \ll x^{1 - n} y^{r - 1} x^{-\delta'},
\end{equation}
where $\delta' = \delta'(n, r, \delta) > 0$.
\end{enumerate}
\end{theorem}

\medskip
\noindent\textbf{Notation.} Throughout the paper, $\varepsilon > 0$ denotes an arbitrary sufficiently small fixed real number, $e(t) = e^{2\pi i t}$, $[t]$ and $\{t\} = t - [t]$ are the integer and fractional parts of $t$, $\|t\| = \min(\{t\}, 1 - \{t\})$, and $C_n^j = \binom{n}{j}$. The implied constants in the $O$- and Vinogradov $\ll$-symbols may depend only on $n$ and the parameters specified in the statements of the corresponding results. For natural numbers $s, n$ and a real number $P \geqslant 1$, $I_{s,n}(P)$ denotes Vinogradov's integral, i.e., the number of solutions in integers $1 \leqslant u_1, \dots, u_s, v_1, \dots, v_s \leqslant P$ of the system of Diophantine equations
\[
u_1^j + \dots + u_s^j = v_1^j + \dots + v_s^j, \qquad j = 1, 2, \dots, n.
\]

\section{Auxiliary Results}

\begin{lemma}[{\cite{BDG-2016, Bourgain-2017, Wooley-2019}}]\label{lem:1}
Let $n \geqslant 2$ and $s \geqslant 1$ be natural numbers, and let $P \geqslant 1$. Then:
\begin{enumerate}
\item[{\rm 1)}] for any $\varepsilon > 0$,
\[
I_{s,n}(P) \ll P^{\varepsilon}\left(P^s + P^{2s - \frac{n(n+1)}{2}}\right);
\]
\item[{\rm 2)}] for $s \geqslant \frac{n(n+1)}{2} + 1$, the bound holds without the factor $P^{\varepsilon}$:
\[
I_{s,n}(P) \ll P^{2s - \frac{n(n+1)}{2}}.
\]
\end{enumerate}
\end{lemma}

\begin{lemma}[{\cite{AKCh-1987}}]\label{lem:2}
Let $(a, q) = 1$, where $q$ is a natural number. Then the complete rational exponential sum
\[
S(a, q) = \sum_{k=1}^{q} e\left(\frac{a k^n}{q}\right)
\]
satisfies the bound
\[
S(a, q) \ll q^{1 - \frac{1}{n}}.
\]
\end{lemma}

\begin{lemma}[{\cite{AKCh-1987}}]\label{lem:3}
Let a real-valued function $f(u)$ and a monotone function $g(u)$ on the interval $[a, b]$ satisfy the following conditions: $f'(u)$ is monotone, $|f'(u)| \geqslant m_1 > 0$, and $|g(u)| \leqslant M$. Then
\[
\left|\int_a^b g(u) e(f(u))\,du\right| \ll \frac{M}{m_1},
\]
where the implied constant in the Vinogradov symbol is absolute.
\end{lemma}

\begin{lemma}[{\cite{WhittakerWatson-1963}}]\label{lem:4}
For every natural number $r \geqslant 2$,
\[
\int_0^{\infty} \frac{\sin^r t}{t^r}\,dt = \pi\,\gamma(r),
\]
where
\[
\gamma(r) = \frac{1}{2^r (r - 1)!} \sum_{0 \leqslant j < r/2} (-1)^j C_r^j (r - 2j)^{r - 1}.
\]
\end{lemma}

By Dirichlet's approximation theorem, every real number $\alpha$ in the interval $[-\varkappa, 1 - \varkappa]$, $\varkappa\tau = 1$, can be represented in the form
\begin{equation}\label{eq:10}
\alpha = \frac{a}{q} + \lambda, \qquad (a, q) = 1, \qquad 1 \leqslant q \leqslant \tau, \qquad |\lambda| \leqslant \frac{1}{q\tau}.
\end{equation}

The behaviour of the short sums $T_n(\alpha; x, y)$ on major arcs is described by the following theorem and its corollaries, which generalize R.\,C.~Vaughan's result~\cite{Vaughan-1984} for complete Weyl sums (for $n = 3$, see~\cite{RakhmonovZKh-2014}; for arbitrary $n \geqslant 3$, see~\cite{Rakhmonov-2024}).

\begin{theorem}[{\cite{RakhmonovZKh-2014, Rakhmonov-2024}}]\label{thm:5}
Let $x \geqslant 4$, $x^{\frac{1}{2}} \leqslant y \leqslant \frac{1}{2}x$, let $\alpha$ be given by~\eqref{eq:10}, and let $\tau \geqslant 2(n - 1)n x^{n-2} y$. Then for $\{n|\lambda| x^{n-1}\} \leqslant \frac{1}{2q}$ one has the asymptotic formula
\[
T_n(\alpha; x, y) = \frac{S(a, q)}{q} T_n(\lambda; x, y) + O\left(q^{\frac{1}{2} + \varepsilon}\right),
\]
whereas for $\{n|\lambda| x^{n-1}\} > \frac{1}{2q}$ one has the bound
\[
|T_n(\alpha; x, y)| \ll q^{1 - \frac{1}{n}} \ln(2q) + \min\left(y q^{-\frac{1}{n}},\; |\lambda|^{-\frac{1}{2}} x^{1 - \frac{n}{2}} q^{-\frac{1}{n}}\right).
\]
\end{theorem}

In treating the integral over the major arcs, we shall need two corollaries of Theorem~\ref{thm:5}.

\begin{corollary}[{\cite{Rakhmonov-2024}}]\label{cor:4}
Let $x \geqslant 4$, $x^{\frac{1}{2}} \leqslant y \leqslant \frac{1}{2}x$, let $\alpha$ be given by~\eqref{eq:10}, $\tau \geqslant 2(n - 1)n x^{n-2} y$, and $|\lambda| \leqslant \frac{1}{2nq x^{n-1}}$. Then
\[
T_n(\alpha; x, y) = \frac{y}{q} S(a, q)\,\gamma(\lambda; x, y) + O\left(q^{\frac{1}{2} + \varepsilon}\right),
\]
where
\[
\gamma(\lambda; x, y) = \int_{-0.5}^{0.5} e\left(\lambda\left(x - \frac{y}{2} + yt\right)^n\right) dt.
\]
\end{corollary}

\begin{corollary}[{\cite{Rakhmonov-2024}}]\label{cor:5}
Let $x \geqslant 4$, $x^{\frac{1}{2}} \leqslant y \leqslant \frac{1}{2}x$, let $\alpha$ be given by~\eqref{eq:10}, $\tau \geqslant 2(n - 1)n x^{n-2} y$, and $\frac{1}{2nq x^{n-1}} < |\lambda| \leqslant \frac{1}{q\tau}$. Then
\[
|T_n(\alpha; x, y)| \ll q^{1 - \frac{1}{n}} \ln(2q) + \min\left(y q^{-\frac{1}{n}},\; x^{\frac{1}{2}} q^{\frac{1}{2} - \frac{1}{n}}\right).
\]
\end{corollary}

Detailed proofs of Theorem~\ref{thm:5} and Corollaries~\ref{cor:4} and~\ref{cor:5} are given in~\cite{Rakhmonov-2024}.

\section{Proof of Theorem~\ref{thm:4} on the Estimate for Short Weyl Sums on Minor Arcs}

\begin{proof}[Proof of Theorem~\ref{thm:4}]
Set $x_0 = [x - y]$, $Y = [x] - [x - y]$, and consider the shifted polynomial
\[
\widetilde{f}(u) = \alpha\bigl((x_0 + u)^n - x_0^n\bigr) = \sum_{j = 1}^{n} \tilde{\alpha}_j u^j,
\qquad
\tilde{\alpha}_j = C_n^j \alpha x_0^{n - j} \quad (1 \leqslant j \leqslant n).
\]
For $x \geqslant 12$ and $x^{\frac{1}{2}} \leqslant y \leqslant \frac{1}{2}x$, we have $x_0 \geqslant \frac{x}{3}$ and $\frac{3}{4} y \leqslant Y \leqslant \frac{5}{4} y$; in particular, since $c_n \leqslant \frac{1}{4}$, it follows that $Q \leqslant c_n y \leqslant Y$.

\smallskip
\noindent\textbf{1.}
We first show that for $\alpha \in \mathfrak{m}(Q, \tau)$ and $1 \leqslant Q \leqslant c_n y$, there exists no natural number $\tilde{q} \leqslant Q$ such that
\begin{equation}\label{eq:minor-1}
\|\tilde{q} \tilde{\alpha}_j\| \leqslant Q Y^{-j} \qquad \text{for all } j = 2, 3, \dots, n.
\end{equation}
Suppose the contrary. For $j = n$ we have $\tilde{\alpha}_n = \alpha$; write $\tilde{q}\alpha = a + \lambda_0$, where $a \in \mathbb{Z}$ and $|\lambda_0| = \|\tilde{q}\alpha\| \leqslant Q Y^{-n}$. Reducing the fraction $a / \tilde{q}$ to lowest terms as $m + a' / q$ ($0 \leqslant a' < q$, $(a', q) = 1$, $q \mid \tilde{q}$), we obtain $1 \leqslant q \leqslant \tilde{q} \leqslant Q$ and $\|\alpha - a' / q\| = |\lambda_0| / \tilde{q}$ (since $|\lambda_0|/\tilde{q} \leqslant Q Y^{-n} < \frac{1}{2}$). Because $\alpha \notin \mathfrak{M}(Q, \tau)$, we must have $|\lambda_0| / \tilde{q} > (q\tau)^{-1} \geqslant (\tilde{q}\tau)^{-1}$, whence $|\lambda_0| > \tau^{-1}$.

Set $\theta_j = C_n^j \lambda_0 x_0^{n - j}$ ($2 \leqslant j \leqslant n$). Since $\tilde{q}\tilde{\alpha}_j = C_n^j a x_0^{n - j} + \theta_j$ and $C_n^j a x_0^{n - j} \in \mathbb{Z}$, it follows from~\eqref{eq:minor-1} that $\|\theta_j\| \leqslant Q Y^{-j}$ ($2 \leqslant j \leqslant n$). As $|\theta_n| = |\lambda_0| \leqslant Q Y^{-n} < \frac{1}{2}$, there exists a smallest index $j_0 \in \{2, \dots, n\}$ for which $|\theta_{j_0}| < \frac{1}{2}$; then $|\theta_{j_0}| = \|\theta_{j_0}\| \leqslant Q Y^{-j_0}$.
\begin{itemize}
\item If $j_0 = 2$, then from $|\lambda_0| > \tau^{-1}$, $\tau \leqslant C_0 x^{n - 2} y$, $x_0 \geqslant \frac{x}{3}$, and $Y \geqslant \frac{3}{4} y$ we obtain
\[
\frac{C_n^2}{3^{n - 2} C_0 y}
\leqslant \frac{C_n^2 x^{n - 2}}{3^{n - 2} \tau}
< C_n^2 |\lambda_0| x_0^{n - 2} = |\theta_2| \leqslant \frac{Q}{Y^2} \leqslant \frac{16 Q}{9 y^2},
\]
contradicting $Q \leqslant c_n y$.
\item If $3 \leqslant j_0 \leqslant n$, then by the minimality of $j_0$ we have $|\theta_{j_0 - 1}| \geqslant \frac{1}{2}$; using $x_0 < x$, $Y \geqslant \frac{3}{4} y$, and $y^2 \geqslant x$, we find
\[
\frac{1}{2 n x}
< \frac{n - j_0 + 1}{j_0 x_0}\, |\theta_{j_0 - 1}|
= |\theta_{j_0}| \leqslant \frac{Q}{Y^3} \leqslant \frac{64 Q}{27 y^3},
\]
whence $Q > \frac{27}{128 n} \frac{y^3}{x} \geqslant \frac{27}{128 n} y$, again contradicting $Q \leqslant c_n y$.
\end{itemize}

\smallskip
\noindent\textbf{2.}
For any integer $z$ in the interval $1 \leqslant z \leqslant Y$, shifting the variable of summation gives
\[
T_n(\alpha; x, y) = e(\alpha x_0^n) \sum_{u=1}^{Y} e\bigl(\widetilde{f}(u)\bigr)
= e(\alpha x_0^n) \sum_{1 - z \leqslant u \leqslant Y - z} e\bigl(\widetilde{f}(u + z)\bigr).
\]
Since $[1 - z, Y - z] \subset [-Y, Y]$, orthogonality yields
\[
|T_n(\alpha; x, y)| = \left|\int_0^1 \left(\sum_{-Y \leqslant u \leqslant Y} e\bigl(\widetilde{f}(u + z) + \xi u\bigr)\right)
\left(\sum_{1 - z \leqslant m \leqslant Y - z} e(-\xi m)\right) d\xi\right|.
\]
Using the bound $\int_0^1 \bigl|\sum_{1 - z \leqslant m \leqslant Y - z} e(-\xi m)\bigr|\,d\xi \leqslant \int_0^1 \min\bigl(Y, \frac{1}{2\|\xi\|}\bigr)\,d\xi \ll \ln(2Y)$ and averaging over all $1 \leqslant z \leqslant Y$, we obtain
\begin{equation}\label{eq:17}
|T_n(\alpha; x, y)| \leqslant \frac{1}{Y} \sum_{z=1}^{Y} \int_0^1 \left|\sum_{-Y \leqslant u \leqslant Y} e\bigl(\widetilde{f}(u + z) + \xi u\bigr)\right| \min\left(Y, \frac{1}{2\|\xi\|}\right) d\xi.
\end{equation}

By the binomial theorem, $\widetilde{f}(u + z) - \widetilde{f}(z) + \xi u = \alpha u^n + \sum_{r = 1}^{n - 1} \beta_r(z, \xi) u^r$, where
\[
\beta_1(z, \xi) = \xi + \sum_{m = 1}^{n} m \tilde{\alpha}_m z^{m - 1},
\qquad
\beta_r(z) = \sum_{m = r}^{n} C_m^r \tilde{\alpha}_m z^{m - r} \quad (2 \leqslant r \leqslant n - 1).
\]
For arbitrary real numbers $b_1, \dots, b_{n-1}$, denote
\[
W(\alpha; \mathbf{b}) = \sum_{-Y \leqslant u \leqslant Y} e\left(\alpha u^n + \sum_{r=1}^{n-1} b_r u^r\right),
\qquad
W_v(\alpha; \mathbf{b}) = \sum_{-Y \leqslant u \leqslant v} e\left(\alpha u^n + \sum_{r=1}^{n-1} b_r u^r\right).
\]
Applying H\"older's inequality with exponent $2s \geqslant 2$ to~\eqref{eq:17} with respect to $z$ and the measure $\min\bigl(Y, \frac{1}{2\|\xi\|}\bigr)\,d\xi$, we obtain
\begin{equation}\label{eq:19}
\begin{aligned}
|T_n(\alpha; x, y)|^{2s} &\ll (\ln 2Y)^{2s - 1} \frac{1}{Y} \int_0^1 \left(\sum_{z=1}^{Y} \left|W\bigl(\alpha; \beta_1(z, \xi), \beta_2(z), \dots, \beta_{n-1}(z)\bigr)\right|^{2s}\right) \\
&\quad \times \min\left(Y, \frac{1}{2\|\xi\|}\right) d\xi.
\end{aligned}
\end{equation}

As in~\cite{AKCh-1987}, for each point $\mathbf{b} = (b_1, \dots, b_{n-1})$ we bound $|W(\alpha; \mathbf{b})|^{2s}$ by an integral over the parallelepiped
\[
\Omega(\mathbf{b}) = \prod_{r=1}^{n-1} \left[b_r - \frac{1}{2}Y^{-r},\; b_r + \frac{1}{2}Y^{-r}\right]
\]
of volume $Y^{-\frac{n(n-1)}{2}}$. For any $\boldsymbol{\zeta} \in \Omega(\mathbf{b})$, partial summation with the function $\phi(u) = e\bigl(-\sum_{r=1}^{n-1}(\zeta_r - b_r) u^r\bigr)$ (which satisfies $|\phi(v+1) - \phi(v)| \ll Y^{-1}$ for $|v| \leqslant Y$), raising to the power $2s$, applying H\"older's inequality in $v$, and averaging over $\Omega(\mathbf{b})$ yield
\begin{equation}\label{eq:20}
|W(\alpha; \mathbf{b})|^{2s}
\ll Y^{\frac{n(n-1)}{2}} \int_{\Omega(\mathbf{b})}
\left(|W(\alpha; \boldsymbol{\zeta})|^{2s} + \frac{1}{Y} \sum_{v=-Y}^{Y-1} |W_v(\alpha; \boldsymbol{\zeta})|^{2s}\right) d\boldsymbol{\zeta}.
\end{equation}

Let $M(\alpha)$ denote the maximum multiplicity of overlap modulo~$1$ of the parallelepipeds $\Omega(\beta_1(z, \xi), \beta_2(z), \dots, \beta_{n-1}(z))$ ($1 \leqslant z \leqslant Y$); note that $M(\alpha)$ is independent of $\xi$, since $\xi$ cancels in the difference $\beta_1(z_1, \xi) - \beta_1(z_2, \xi)$. We show that uniformly for $\alpha \in \mathfrak{m}(Q, \tau)$,
\begin{equation}\label{eq:mult-bound}
M(\alpha) \ll \frac{Y}{Q}.
\end{equation}
Suppose the contrary: let $M(\alpha) \geqslant Y / R$, where $R = \delta_n Q$ with a sufficiently small constant $\delta_n \in (0, \frac{1}{4}]$ depending only on $n$. Let $\boldsymbol{\zeta}_0 \in [0, 1)^{n - 1}$ belong to $M(\alpha)$ parallelepipeds, let $z_0 \in \{1, \dots, Y\}$ be one of the corresponding indices, and let $\mathcal{H} \subset (-Y, Y)$ be the set of differences $h = z - z_0$ for these indices; then $|\mathcal{H}| = M(\alpha) \geqslant Y / R \geqslant 2$ (if $\delta_n Q < 1$, the inequality $M(\alpha) \geqslant Y / R > Y$ is impossible, so $R \geqslant 1$). We show that this contradicts Step~1.

\emph{a)} Set $\alpha_m^* = \beta_m(z_0)$ ($2 \leqslant m \leqslant n$, $\alpha_n^* = \alpha$) and $\Delta_r(h) = \beta_r(z_0 + h) - \beta_r(z_0) = \sum_{m = r + 1}^{n} C_m^r \alpha_m^* h^{m - r}$, so that $\|\Delta_r(h)\| \leqslant Y^{-r}$ for all $h \in \mathcal{H}$ and $1 \leqslant r \leqslant n - 1$. Putting $B_j = \frac{n!}{(j - 1)!}$ (for $m \geqslant j + 1$, the ratio $B_{j + 1} / B_m = (m - 1)! / j!$ is an integer), downward induction from $j = n$ to $j = 2$ via the identity
\[
B_j \alpha_j^* h = B_{j + 1} \Delta_{j - 1}(h) - \sum_{m = j + 1}^{n} C_m^{j - 1} \frac{B_{j + 1}}{B_m} (B_m \alpha_m^* h)\, h^{m - j}
\]
gives $\|B_j \alpha_j^* h\| \ll Y^{-(j - 1)}$. Hence, for $\xi_j = n!\, \alpha_j^* = (j - 1)! B_j \alpha_j^*$, we have $\|\xi_j h\| \leqslant c_n^{(1)} Y^{-(j - 1)}$ ($2 \leqslant j \leqslant n$, $h \in \mathcal{H}$).

\emph{b)} By the pigeonhole principle, there exist $h_1, h_2 \in \mathcal{H}$ with $1 \leqslant h_0 = |h_1 - h_2| \leqslant 4R$ such that $\|h_0 \xi_j\| \leqslant 2 c_n^{(1)} Y^{-(j - 1)}$. Writing $\xi_j = a_j / h_0 + \lambda_j$, $d = (h_0, a_2, \dots, a_n)$, $q_1 = h_0 / d \leqslant 4R$, and $a_j' = a_j / d$, we have $(q_1, a_2', \dots, a_n') = 1$ and $q_1 |\lambda_j| \leqslant 2 c_n^{(1)} Y^{-(j - 1)}$. Since $q_1 \leqslant 4 \delta_n Q \leqslant Y$, for every $h \in \mathcal{H}$ we obtain $\|a_j' h / q_1\| \leqslant \frac{3 c_n^{(1)}}{q_1} Y^{-(j - 2)}$ ($2 \leqslant j \leqslant n$). For $Y > 3 c_n^{(1)}$ (for $Y \leqslant 3 c_n^{(1)}$ the bound~\eqref{eq:mult-bound} is trivial), this implies $a_j' h \equiv 0 \pmod{q_1}$ for $3 \leqslant j \leqslant n$ and $a_2' h \equiv v \pmod{q_1}$ with $|v| \leqslant 3 c_n^{(1)}$. By B\'ezout's identity, $u_0 q_1 + \sum_{j = 2}^{n} u_j a_j' = 1$, whence $h \equiv u_2 v \pmod{q_1}$; thus $\mathcal{H}$ lies in at most $O(1)$ residue classes modulo $q_1$.

\emph{c)} One of these classes $h = q_1 t + r_0$ contains a subset $\mathcal{H}_0 \subset \mathcal{H}$ of cardinality $|\mathcal{H}_0| \gg Y / R$, where $t$ runs over an interval of length $\leqslant 2Y / q_1$, while the linear function $q_1 \lambda_j t + \xi_j r_0 \equiv \xi_j h \pmod{1}$ varies by $O(1)$ on this interval and satisfies $\|q_1 \lambda_j t + \xi_j r_0\| \leqslant c_n^{(1)} Y^{-(j - 1)}$. Therefore, for $\lambda_j \neq 0$, the number of admissible values of $t$ is $O\bigl(1 + (q_1 |\lambda_j| Y^{j - 1})^{-1}\bigr)$; for sufficiently small $\delta_n$ (since $Y / R \geqslant 3 / \delta_n$), this yields $q_1 |\lambda_j| \ll R Y^{-j}$, while for $\lambda_j = 0$ the latter estimate is trivial ($2 \leqslant j \leqslant n$). Setting $\tilde{q} = n!\, q_1 \leqslant 4 n!\, \delta_n Q$, we obtain $\|\tilde{q}\alpha_j^*\| \ll \delta_n Q Y^{-j}$, and the inverse shift $\tilde{\alpha}_j = \sum_{m = j}^{n} C_m^j \alpha_m^* (-z_0)^{m - j}$ gives $\|\tilde{q}\tilde{\alpha}_j\| \ll \delta_n Q Y^{-j}$. For sufficiently small $\delta_n$, this implies $\tilde{q} \leqslant Q$ and $\|\tilde{q}\tilde{\alpha}_j\| \leqslant Q Y^{-j}$ ($2 \leqslant j \leqslant n$), contradicting Step~1. Thus~\eqref{eq:mult-bound} is established.

\smallskip
\noindent\textbf{3.}
Substituting~\eqref{eq:20} and~\eqref{eq:mult-bound} into~\eqref{eq:19}, observing that the integral over $\boldsymbol{\zeta} \in [0, 1)^{n - 1}$ is independent of $\xi$, and pulling out $\int_0^1 \min\bigl(Y, \frac{1}{2\|\xi\|}\bigr)\,d\xi \ll \ln(2Y)$, we obtain for any natural number $s \geqslant 1$
\begin{equation}\label{eq:minor-key}
|T_n(\alpha; x, y)|^{2s}
\ll (\ln 2Y)^{2s} Y^{\frac{n(n - 1)}{2}} Q^{-1}
\int_{[0, 1)^{n - 1}} \left(|W(\alpha; \boldsymbol{\zeta})|^{2s} + \frac{1}{Y} \sum_{v=-Y}^{Y-1} |W_v(\alpha; \boldsymbol{\zeta})|^{2s}\right) d\boldsymbol{\zeta}.
\end{equation}
By the translation invariance of Vinogradov's system of equations, each integral in~\eqref{eq:minor-key} at fixed $\alpha$ does not exceed $I_{s, n - 1}(2Y + 1)$. Setting $s = \frac{n(n - 1)}{2} + 1$ ($2s = D_n$) and applying part~2) of Lemma~\ref{lem:1} gives the first bound in~\eqref{eq:7}. Setting $s = \frac{n(n - 1)}{2}$ and applying part~1) of Lemma~\ref{lem:1} gives the second bound in~\eqref{eq:7}. Theorem~\ref{thm:4} is proved.
\end{proof}

Corollaries~\ref{cor:2} and~\ref{cor:3} follow immediately from~\eqref{eq:7} upon substituting $\LLx^{D_n(A + 1)} \leqslant Q \leqslant c_n y$ and $y^{\delta} \ll Q \leqslant c_n y$, respectively.

\section{Proof of Theorem~\ref{thm:3} on the Mean Value of Short Weyl Sums}

The following lemma reduces the mean value of the short sum $T_n(\alpha; x, y)$ on $(x - y, x]$ to Vinogradov's integral with an explicit constant $C(s, n)$ (cf.~\cite{Daemen-2010, WeiWooley-2015, MatomakiShao-2021}).

\begin{lemma}\label{lem:5}
Let $n \geqslant 3$ and $s \geqslant 1$ be natural numbers, and let $x, y$ be real numbers satisfying $x \geqslant 4$ and $x^{\frac{1}{2}} \leqslant y \leqslant \frac{1}{2}x$. Set $x_0 = [x - y]$, $Y = [x] - [x - y]$, and $P = \max(y, Y)$. Then
\begin{equation}\label{eq:11}
\int_0^1 |T_n(\alpha; x, y)|^{2s}\,d\alpha
\leqslant C(s, n)\, x_0^{1 - n}\, P^{\frac{n(n+1)}{2} - 1}\, I_{s,n}(P),
\qquad
C(s, n) = \prod_{j=2}^{n} (2s C_n^j + 1).
\end{equation}
\end{lemma}

\begin{proof}
Changing the variable of summation to $m = x_0 + u$ ($1 \leqslant u \leqslant Y$), we write $T_n(\alpha; x, y) = \sum_{u=1}^{Y} e(\alpha (x_0 + u)^n)$. The integral on the left-hand side of~\eqref{eq:11} is then equal to the number of solutions in integers $1 \leqslant u_1, \dots, u_s, v_1, \dots, v_s \leqslant Y$ of the Diophantine equation
\begin{equation}\label{eq:13}
\sum_{i=1}^{s} \bigl((x_0 + u_i)^n - (x_0 + v_i)^n\bigr) = \sum_{j=1}^{n} C_n^j x_0^{n - j} h_j = 0,
\qquad h_j = \sum_{i=1}^{s} (u_i^j - v_i^j).
\end{equation}
Since $1 \leqslant u_i, v_i \leqslant Y \leqslant P$, we have $|h_j| \leqslant s Y^j \leqslant s P^j$ ($1 \leqslant j \leqslant n$).

We estimate the number of admissible tuples $(h_1, \dots, h_n)$. Set $d_{n+1} = 0$ and determine $h_k$ successively for $k = n, n - 1, \dots, 2$. If before step $k$ the integers $h_n, \dots, h_{k+1}$ are fixed and an integer $d_{k+1}$ has been determined such that~\eqref{eq:13} is equivalent to $\sum_{j=1}^{k} C_n^j x_0^{k - j} h_j + d_{k+1} = 0$, then isolating the term $j = k$ yields $C_n^k h_k \equiv -d_{k+1} \pmod{x_0}$. The integer $t_k = C_n^k h_k$ lies in the interval $[-s C_n^k P^k, s C_n^k P^k]$ of length $2s C_n^k P^k$ and in a fixed residue class modulo $x_0$, so the number of possible values of $h_k$ does not exceed $2s C_n^k P^k / x_0 + 1$. Once $h_k$ is fixed, the integer $d_k = (C_n^k h_k + d_{k+1}) / x_0$ is uniquely determined, and after step $k = 2$ the equation $n h_1 + d_2 = 0$ determines $h_1$ uniquely.

Since $P^k \geqslant P^2 \geqslant y^2 \geqslant x > x - y \geqslant x_0$ ($2 \leqslant k \leqslant n$), we have $2s C_n^k P^k / x_0 + 1 \leqslant (2s C_n^k + 1) P^k / x_0$. Multiplying over $k = 2, \dots, n$, we obtain at most $C(s, n)\, x_0^{1 - n}\, P^{\frac{n(n+1)}{2} - 1}$ admissible tuples $(h_1, \dots, h_n)$. For each fixed tuple, by orthogonality the number of solutions of the system $\sum_{i=1}^s (u_i^j - v_i^j) = h_j$ ($1 \leqslant j \leqslant n$) does not exceed $I_{s,n}(Y) \leqslant I_{s,n}(P)$. Multiplying these bounds gives~\eqref{eq:11}.
\end{proof}

\begin{proof}[Proof of part~1) of Theorem~\ref{thm:3}]
Under the hypotheses of the theorem, $x_0 = [x - y] \geqslant \frac{1}{4}x$ and $y \leqslant P < y + 1 \leqslant \frac{3}{2}y$, so $x_0^{1 - n} \ll x^{1 - n}$ and $P \asymp y$. For $s = \frac{n(n+1)}{2}$, Lemmas~\ref{lem:5} and~\ref{lem:1}(1) yield~\eqref{eq:5}. For $s_0 = \frac{n(n+1)}{2} + 1$, Lemmas~\ref{lem:5} and~\ref{lem:1}(2) give $\int_0^1 |T_n(\alpha; x, y)|^{2s_0}\,d\alpha \ll x^{1 - n} y^{2s_0 - 1}$. For any real $r \geqslant 2s_0$, the trivial bound $|T_n(\alpha; x, y)| \leqslant Y \ll y$ gives $|T_n|^r \leqslant Y^{r - 2s_0} |T_n|^{2s_0}$, which immediately implies the upper bound in~\eqref{eq:6}.

For the lower bound for any real $r > 0$, note that when $|\alpha| \leqslant (8n x^{n - 1} y)^{-1}$, every $m \in (x - y, x]$ satisfies $|\alpha(m^n - (x - y)^n)| \leqslant \frac{1}{8}$, whence $|T_n(\alpha; x, y)| \geqslant \frac{1}{\sqrt{2}} Y \gg y$. Integrating over this interval yields $\int_0^1 |T_n(\alpha; x, y)|^r\,d\alpha \gg y^r (x^{n - 1} y)^{-1} = x^{1 - n} y^{r - 1}$.
\end{proof}

To prove part~2) of Theorem~\ref{thm:3}, we establish two auxiliary lemmas.

\begin{lemma}\label{lem:6}
Let $n \geqslant 3$, $x \geqslant 4$, $x^{\frac{1}{2}} \leqslant y \leqslant \frac{1}{2}x$, and let $\varepsilon > 0$ be arbitrary. Then:
\begin{enumerate}
\item[{\rm 1)}] for each integer $1 \leqslant j \leqslant n$,
\begin{equation}\label{eq:hua-short}
\int_0^1 |T_n(\alpha; x, y)|^{2^j}\,d\alpha \ll y^{2^j - j + \varepsilon};
\end{equation}
\item[{\rm 2)}] for each integer $1 \leqslant t \leqslant n - 1$,
\begin{equation}\label{eq:mvt-inter}
\int_0^1 |T_n(\alpha; x, y)|^{t(t + 1)}\,d\alpha \ll x^{-(t - 1)} y^{t(t + 1) - 1 + \varepsilon}.
\end{equation}
\end{enumerate}
\end{lemma}

\begin{proof}
1) We prove by induction on $j \in \{1, \dots, n\}$ the bound $O_{n, \varepsilon'}(x^{\varepsilon'} y^{2^j - j})$ for any $\varepsilon' > 0$. For $j = 1$, the bound follows from Parseval's identity. Passing from $j - 1$ to $j$, we apply $(j - 1)$-fold Weyl differencing:
\[
|T_n(\alpha; x, y)|^{2^{j - 1}} \leqslant (2Y)^{2^{j - 1} - j} \sum_{|h_1| < Y} \cdots \sum_{|h_{j - 1}| < Y} \sum_{m \in I(\mathbf{h})} e\bigl(\alpha\,\Delta_{j - 1}(m^n; h_1, \dots, h_{j - 1})\bigr),
\]
where $\Delta_{j - 1}$ is the $(j - 1)$-th forward difference and $I(\mathbf{h}) \subset (x - y, x]$ is the interval of integers $m$ for which all shifts $m + \sum \epsilon_i h_i$ ($\epsilon_i \in \{0, 1\}$) lie in $(x - y, x]$. Multiply by $|T_n(\alpha; x, y)|^{2^{j - 1}}$ and integrate over $[0, 1]$. The contribution of degenerate tuples (with at least one $h_i = 0$; there are $O(Y^{j - 2})$ such tuples, with $|I(\mathbf{h})| \leqslant Y$) is $O_{n, \varepsilon'}(x^{\varepsilon'} y^{2^j - j})$ by the induction hypothesis. For non-degenerate tuples ($h_1 \cdots h_{j - 1} \neq 0$), the integer
\[
M = \Delta_{j - 1}(m^n; h_1, \dots, h_{j - 1}) = h_1 \cdots h_{j - 1}\, \frac{n!}{(n - j + 1)!} \int_{[0, 1]^{j - 1}} \Bigl(m + \sum_{i = 1}^{j - 1} t_i h_i\Bigr)^{n - j + 1} d\mathbf{t}
\]
is non-zero, satisfies $|M| \leqslant n!\, x^n$, is divisible by $h_1 \cdots h_{j - 1}$, and is strictly monotone in $m$. Hence, for each $M \neq 0$, by the classical divisor bound there are $O_{n, \varepsilon'}(x^{\varepsilon'})$ choices for $(h_1, \dots, h_{j - 1})$, after which $m$ is uniquely determined. Since $\sum_{M \in \mathbb{Z}} \int_0^1 |T_n|^{2^{j - 1}} e(\alpha M)\,d\alpha = Y^{2^{j - 1}}$, the non-degenerate contribution is likewise $O_{n, \varepsilon'}(x^{\varepsilon'} y^{2^j - j})$. Choosing $\varepsilon' = \varepsilon / 2$ (as $y \geqslant x^{\frac{1}{2}}$, we have $x^{\varepsilon'} \leqslant y^{\varepsilon}$) yields~\eqref{eq:hua-short}.

2) For $t = 1$, the bound~\eqref{eq:mvt-inter} reduces to Parseval's identity. Let $2 \leqslant t \leqslant n - 1$, $s = \frac{t(t + 1)}{2}$, $x_0 = [x - y] \asymp x$, and $Y = [x] - [x - y] \asymp y$. Dividing equation~\eqref{eq:13} by $x_0^{n - j}$ for each $j \in \{1, \dots, t - 1\}$ and moving the terms with $l \geqslant j + 1$ to the right-hand side, we get
\[
\left|C_n^j h_j + \sum_{l = 1}^{j - 1} C_n^l x_0^{j - l} h_l\right|
\leqslant s \frac{Y^{j + 1}}{x_0} \sum_{l = j + 1}^{n} C_n^l \left(\frac{Y}{x_0}\right)^{l - j - 1}
\ll \frac{y^{j + 1}}{x}.
\]
Since $y^{j + 1} / x \geqslant y^2 / x \geqslant 1$, estimating the number of possible values of $h_j$ successively for $j = 1, \dots, t - 1$ gives at most $O\bigl(\prod_{j = 1}^{t - 1} \frac{y^{j + 1}}{x}\bigr) = O\bigl(x^{-(t - 1)} y^{\frac{t(t + 1)}{2} - 1}\bigr)$ admissible tuples $(h_1, \dots, h_{t - 1})$. For each fixed $(h_1, \dots, h_{t - 1})$, by orthogonality the number of solutions of the system does not exceed the integral
\[
I_t = \int_{[0, 1)^t} \left|\sum_{u = 1}^{Y} e\bigl(\beta_1 u + \dots + \beta_{t - 1} u^{t - 1} + \alpha_t \Psi(u)\bigr)\right|^{t(t + 1)} d\beta_1 \cdots d\beta_{t - 1}\, d\alpha_t,
\]
where $\Psi(u) = \sum_{j = t}^{n} C_n^j x_0^{n - j} u^j$. Setting $L_t = C_n^t x_0^{n - t} Y^t \geqslant Y^t$ and introducing the normalized curve $\Gamma(v) = \bigl(v, v^2, \dots, v^{t - 1}, L_t^{-1}\Psi(Yv)\bigr)$ on $[0, 1]$, we note that $(x_0 + Yv)^n - \Psi(Yv)$ is a polynomial of degree $< t$, whence $\bigl(L_t^{-1}\Psi(Yv)\bigr)^{(t)} = t!\bigl(1 + \frac{Y}{x_0}v\bigr)^{n - t}$. Thus $\|\Gamma\|_{C^{t + 1}([0, 1])} \ll 1$, and the Wronskian of $\Gamma$ equals $\bigl(\prod_{k = 1}^{t} k!\bigr)\bigl(1 + \frac{Y}{x_0}v\bigr)^{n - t} \asymp 1$ uniformly in $x, y$ (since $0 \leqslant Y / x_0 \leqslant 2$). By $1$-periodicity of the integrand, we extend the integration in $\beta_j$ to $[0, Y^{t - j}]$ ($1 \leqslant j \leqslant t - 1$, introducing a factor $Y^{-\frac{t(t - 1)}{2}}$) and make the change of variables $\eta_j = Y^j \beta_j \in [0, Y^t]$, $\eta_t = L_t \alpha_t \in [0, L_t]$ (with Jacobian $L_t^{-1} Y^{-\frac{t(t - 1)}{2}}$). Partitioning $[0, L_t]$ into $L_t / Y^t = C_n^t x_0^{n - t}$ intervals of length $Y^t$ and observing that translating the cube $[0, Y^t]^t$ merely multiplies the terms of the sum by numbers of modulus~$1$, while partitioning $[0, 1]$ into $O(1)$ sufficiently short intervals reduces $\Gamma$, after a linear change of variable and normalization, to a curve close in $C^{t + 1}$ to $(v, v^2, \dots, v^t)$, we apply on each cube of side length $Y^t$ the mean value theorem for exponential sums along non-degenerate curves in $\mathbb{R}^t$~\cite{BD-2015, BDG-2016} with a constant depending only on $n$ and $\varepsilon$, uniformly in $x, y$:
\[
I_t \ll \frac{1}{L_t Y^{t(t - 1)}} \cdot \frac{L_t}{Y^t} \cdot Y^{t^2} \cdot Y^{\frac{t(t + 1)}{2} + \varepsilon} = Y^{\frac{t(t + 1)}{2} + \varepsilon}.
\]
Multiplying by the number of tuples $(h_1, \dots, h_{t - 1})$ yields~\eqref{eq:mvt-inter}.
\end{proof}

\begin{lemma}\label{lem:7}
Under the hypotheses of Theorem~\ref{thm:4} {\rm(}with $1 \leqslant Q \leqslant c_n y${\rm)}, for any $\varepsilon > 0$,
\begin{equation}\label{eq:minor-mvt}
\int_{\mathfrak{m}(Q, \tau)} |T_n(\alpha; x, y)|^{n(n + 1)}\,d\alpha \ll y^{n^2 + \varepsilon} Q^{-1}.
\end{equation}
\end{lemma}

\begin{proof}
We integrate inequality~\eqref{eq:minor-key} with $s = \frac{n(n + 1)}{2}$ over $\alpha \in \mathfrak{m}(Q, \tau) \subset [-\varkappa, 1 - \varkappa)$ (by $1$-periodicity of the integrand, the integral over $[-\varkappa, 1 - \varkappa)$ coincides with the integral over $[0, 1)$). By the translation invariance of Vinogradov's system of equations, the integral over $(\alpha, \boldsymbol{\zeta}) \in [0, 1)^n$ of each term in~\eqref{eq:minor-key} does not exceed the $n$-dimensional integral $I_{s, n}(2Y + 1)$. Applying part~1) of Lemma~\ref{lem:1}, we obtain
\[
\int_{\mathfrak{m}(Q, \tau)} |T_n(\alpha; x, y)|^{n(n + 1)}\,d\alpha
\ll (\ln 2Y)^{n(n + 1)} Y^{\frac{n(n - 1)}{2}} Q^{-1} \cdot Y^{\frac{n(n + 1)}{2} + \frac{\varepsilon}{2}}
\ll y^{n^2 + \varepsilon} Q^{-1}.
\]
\end{proof}

\begin{proof}[Proof of part~2) of Theorem~\ref{thm:3}]
Let $r \in (r_{\min}(n),\, n(n + 1)]$, $\delta > 0$, $x^{\theta_{n, r} + \delta} \leqslant y \leqslant \frac{1}{2}x$, let $\tau$ satisfy~\eqref{eq:tau-cond}, and let $c_1 y \leqslant Q \leqslant c_n y$ ($0 < c_1 \leqslant c_n$). For bounded $x$ the estimates~\eqref{eq:6b}--\eqref{eq:6c} are trivial, so we may assume $x \geqslant x_0(n, C_0, c_1)$ sufficiently large that the conditions $x \geqslant 12$ and $Q \geqslant 1$ of Theorem~\ref{thm:4} hold. Decompose $[-\varkappa, 1 - \varkappa) = \mathfrak{M}_1 \cup \mathfrak{M}_2 \cup \mathfrak{m}$, where $\mathfrak{M}_1 = \mathfrak{M}_1(Q)$ and $\mathfrak{M}_2 = \mathfrak{M}(Q, \tau) \setminus \mathfrak{M}_1(Q)$. Note that $r > r_{\min}(n) \geqslant \max(8, 2n)$.

\begin{itemize}
\item On $\mathfrak{M}_1$, by Corollary~\ref{cor:4} and Lemma~\ref{lem:3} we have $|T_n(\alpha; x, y)| \ll q^{-\frac{1}{n}} \min\bigl(y, (|\lambda| x^{n - 1})^{-1}\bigr) + q^{\frac{1}{2} + \varepsilon_1}$. Integrating the $r$-th power over $\mathfrak{M}_1$ and using the convergence of $\sum_{q \geqslant 1} q^{1 - \frac{r}{n}} \ll 1$ (since $r > 2n$) together with the remainder bound $Q^{\frac{r}{2} + 1 + r\varepsilon_1} x^{1 - n} \ll y^{\frac{r}{2} + 1 + r\varepsilon_1} x^{1 - n} \ll\allowbreak x^{1 - n} y^{r - 1}$ (since $r > 8$), we obtain $\int_{\mathfrak{M}_1} |T_n|^r\,d\alpha \ll x^{1 - n} y^{r - 1}$.

\item On $\mathfrak{M}_2$ (which is empty when $\tau \geqslant 2n x^{n - 1}$), we have the estimate
\[
|T_n(\alpha; x, y)| \ll q^{1 - \frac{1}{n}} \ln(2q) + q^{-\frac{1}{n}} \min\bigl(y,\; |\lambda|^{-\frac{1}{2}} x^{1 - \frac{n}{2}}\bigr):
\]
for $\{n|\lambda| x^{n - 1}\} > \frac{1}{2q}$ this is given by the second assertion of Theorem~\ref{thm:5}, while for $\{n|\lambda| x^{n - 1}\} \leqslant \frac{1}{2q}$ it follows from the first assertion of Theorem~\ref{thm:5}, Lemma~\ref{lem:2}, and the second-derivative bound for $T_n(\lambda; x, y)$ using $|(\lambda u^n)''| \asymp |\lambda| x^{n - 2}$ (since the variation of the first derivative on $(x - y, x]$ is at most $n(n - 1)|\lambda| x^{n - 2} y \leqslant \frac{1}{2q} \leqslant \frac{1}{2}$, we have $|T_n(\lambda; x, y)| \ll \min\bigl(y, |\lambda|^{-\frac{1}{2}} x^{1 - \frac{n}{2}}\bigr) + 1$, and the error term $q^{\frac{1}{2} + \varepsilon}$ does not exceed $q^{1 - \frac{1}{n}} \ln(2q)$ in order of magnitude for $n \geqslant 3$).
The contribution of the term $q^{1 - \frac{1}{n}} \ln(2q)$, integrated over a set of measure $\operatorname{meas}(\mathfrak{M}_2) \ll Q \tau^{-1} \ll Q x^{2 - n} y^{-1}$, does not exceed
\[
x^{1 - n} y^{r - 1} \cdot x y^{-r} Q^{r\left(1 - \frac{1}{n}\right) + 1} (\ln 2Q)^r
\ll x^{1 - n} y^{r - 1} \cdot x y^{1 - \frac{r}{n}} (\ln 2y)^r
\ll x^{1 - n} y^{r - 1} x^{-\delta'},
\]
since $\theta_{n, r} \geqslant 1 - \frac{1}{n}$ and $r > r_{\min}(n) > \frac{n(2n - 1)}{n - 1}$. For the second term, we split the summation over $q \leqslant Q$ into $q \leqslant y^2 / x$ and $y^2 / x < q \leqslant Q$:
\begin{align*}
&\sum_{q \leqslant y^2/x} q^{1 - \frac{r}{n}} \int_{|\lambda| > (2nq x^{n-1})^{-1}} (|\lambda| x^{n-2})^{-\frac{r}{2}}\,d\lambda
+ \sum_{y^2/x < q \leqslant Q} q^{1 - \frac{r}{n}} y^r \cdot \frac{1}{q \tau} \\
&\qquad \ll x^{1 - n} y^{r - 1} \left(x^{\frac{r}{n} - 1} y^{3 - \frac{2r}{n}} + x^{\frac{r}{n}} y^{2 - \frac{2r}{n}}\right)
\ll x^{1 - n} y^{r - 1} x^{-\delta'},
\end{align*}
because for $n \geqslant 4$ we have $r > r_{\min}(n) > \frac{2n(n - 1)}{n - 2}$ and $\theta_{n, r} \geqslant 1 - \frac{1}{n}$, whence $\frac{r}{n} + \theta_{n, r}(2 - \frac{2r}{n}) < 0$, while for $n = 3$ and $r \in (8, 12]$ we have $\theta_{3, r} = \frac{8}{r}$, whence $\frac{r}{3} + (\frac{8}{r} + \delta)(2 - \frac{2r}{3}) = \frac{(r - 4)(r - 12)}{3r} - \delta(\frac{2r}{3} - 2) \leqslant -\delta(\frac{2r}{3} - 2) < 0$.

\item On $\mathfrak{m}$, we apply H\"older's inequality to estimate~\eqref{eq:minor-mvt} of Lemma~\ref{lem:7} (which for $Q \geqslant c_1 y$ gives $\int_{\mathfrak{m}} |T_n|^{n(n + 1)}\,d\alpha \ll y^{n^2 - 1 + \varepsilon}$) and to each of the bounds in Lemma~\ref{lem:6}:
\begin{itemize}
\item for each $j \in \{2, \dots, n\}$ with $2^j \leqslant r$ and $2^j < n(n + 1)$ (setting $\vartheta_j = \frac{r - 2^j}{n(n + 1) - 2^j}$), we obtain
\[
\int_{\mathfrak{m}} |T_n(\alpha; x, y)|^r\,d\alpha
\ll y^{(2^j - j)(1 - \vartheta_j) + (n^2 - 1)\vartheta_j + \varepsilon}
= x^{1 - n} y^{r - 1} \cdot x^{n - 1} y^{-E_j(r) + \varepsilon},
\]
where $E_j(r) = n - (n - j + 1)\frac{n(n + 1) - r}{n(n + 1) - 2^j}$;
\item for each $t \in \{1, \dots, n - 1\}$ with $t(t + 1) < r$ (setting $\eta_t = \frac{r - t(t + 1)}{n(n + 1) - t(t + 1)}$), we obtain
\[
\int_{\mathfrak{m}} |T_n(\alpha; x, y)|^r\,d\alpha
\ll x^{1 - n} y^{r - 1} \cdot x^{(n - t)(1 - \eta_t) + (n - 1)\eta_t} y^{-n\eta_t + \varepsilon},
\]
where the ratio of the exponents of $x$ and $y$ is $1 - \frac{1}{n} + \frac{n - t}{n}\cdot\frac{n(n + 1) - r}{r - t(t + 1)}$.
\end{itemize}
Choosing the branch at which the minimum~\eqref{eq:theta-nr} is attained, for $y \geqslant x^{\theta_{n, r} + \delta}$ and sufficiently small $\varepsilon = \varepsilon(n, r, \delta) > 0$ we obtain $\int_{\mathfrak{m}} |T_n|^r\,d\alpha \ll x^{1 - n} y^{r - 1} x^{-\delta'}$ for some $\delta' > 0$; combined with the estimate on $\mathfrak{M}_2$, this gives~\eqref{eq:6c}.
\end{itemize}
Combining the bounds over $\mathfrak{M}_1, \mathfrak{M}_2, \mathfrak{m}$ with the lower bound from part~1) yields~\eqref{eq:6b}. Theorem~\ref{thm:3} is proved.
\end{proof}

\section{Proof of Theorem~\ref{thm:1}}\label{sec:5}

Without loss of generality, we may assume that
\begin{equation}\label{eq:22}
\mu_1 \leqslant \mu_2 \leqslant \dots \leqslant \mu_r.
\end{equation}
Using the notation
\begin{align*}
N_k &= (\mu_k N + H)^{\frac{1}{n}}, & H_k &= (\mu_k N + H)^{\frac{1}{n}} - (\mu_k N - H)^{\frac{1}{n}}, \\
\tau &= 2(n - 1)n N_1^{n-2} H_1, & \varkappa \tau &= 1,
\end{align*}
together with the relation $\sum_{m \in \mathbb{N},\, |m^n - \mu_k N| \leqslant H} e(\alpha m^n) = T_n(\alpha; N_k, H_k) + \theta_k(\alpha)$, where $\theta_k(\alpha) = e(\alpha(N_k - H_k)^n)$ if $N_k - H_k$ is an integer and $\theta_k(\alpha) = 0$ otherwise, we express the number of solutions $J_{n,r}(N, H)$ of~\eqref{eq:1} as
\begin{equation}\label{eq:23}
J_{n,r}(N, H) = \int_{-\varkappa}^{1 - \varkappa} e(-\alpha N) \prod_{k=1}^{r} (T_n(\alpha; N_k, H_k) + \theta_k(\alpha))\,d\alpha.
\end{equation}

The upper endpoint $N_k$ and length $H_k$ of the sum $T_n(\alpha; N_k, H_k)$ are expressed in terms of $N$ and $H$ by the asymptotic formulas
\begin{align}
N_k &= \mu_k^{\frac{1}{n}} N^{\frac{1}{n}} \left(1 + \frac{H}{\mu_k N}\right)^{\frac{1}{n}}
= \mu_k^{\frac{1}{n}} N^{\frac{1}{n}} \left(1 + O\left(\frac{H}{N}\right)\right), \label{eq:24} \\
H_k &= \mu_k^{\frac{1}{n}} N^{\frac{1}{n}} \left(\left(1 + \frac{H}{\mu_k N}\right)^{\frac{1}{n}} - \left(1 - \frac{H}{\mu_k N}\right)^{\frac{1}{n}}\right)
= \frac{2H}{n \mu_k^{1 - \frac{1}{n}} N^{1 - \frac{1}{n}}} \left(1 + O\left(\frac{H^2}{N^2}\right)\right). \label{eq:25}
\end{align}
From~\eqref{eq:22}, \eqref{eq:24}, and~\eqref{eq:25}, it follows that for all $k = 1, \dots, r$ we have $N_k \asymp N^{\frac{1}{n}}$, $H_k \asymp H N^{\frac{1}{n} - 1}$, as well as $N_1 \leqslant N_2 \leqslant \dots \leqslant N_r$ and $H_1 \geqslant H_2 \geqslant \dots \geqslant H_r$.

For $\nu = 1, 2, \dots, r$ and $1 \leqslant i_1 < \dots < i_\nu \leqslant r$, setting $\mathscr{D}_\nu = \{1, 2, \dots, r\} \setminus \{i_1, \dots, i_\nu\}$ and expanding the product in~\eqref{eq:23}, we obtain
\begin{align}
J_{n,r}(N, H) &= \int_{-\varkappa}^{1 - \varkappa} e(-\alpha N) \prod_{k=1}^{r} T_n(\alpha; N_k, H_k)\,d\alpha + R_{n,r}(N, H), \label{eq:26} \\
R_{n,r}(N, H) &= \sum_{\nu=1}^{r-1} \sum_{1 \leqslant i_1 < \dots < i_\nu \leqslant r} \int_{-\varkappa}^{1 - \varkappa} e(-\alpha N) \prod_{k \in \mathscr{D}_\nu} \theta_k(\alpha) \prod_{j=1}^{\nu} T_n(\alpha; N_{i_j}, H_{i_j})\,d\alpha. \nonumber
\end{align}
The term containing $\prod_{k=1}^{r} \theta_k(\alpha)$ vanishes, since when all $N_k - H_k$ are integers we have $\sum_{k=1}^{r}(N_k - H_k)^n = N - rH < N$.

We estimate $R_{n,r}(N, H)$. Using the arithmetic--geometric mean inequality, H\"older's inequality, and part~1) of Theorem~\ref{thm:3} (since $r - 1 \geqslant n(n+1) + 2$ and $N_k^{\frac{1}{2}} \leqslant H_k \leqslant \frac{1}{2} N_k$), we find
\begin{align*}
|R_{n,r}(N, H)| &\leqslant \sum_{\nu=1}^{r-1} \frac{1}{\nu} \sum_{1 \leqslant i_1 < \dots < i_\nu \leqslant r} \sum_{j=1}^{\nu} \left(\int_0^1 \left|T_n(\alpha; N_{i_j}, H_{i_j})\right|^{r - 1}\,d\alpha\right)^{\frac{\nu}{r - 1}} \\
&\ll \sum_{k=1}^{r} \sum_{\nu=1}^{r-1} \left(N_k^{1 - n} H_k^{r - 2}\right)^{\frac{\nu}{r - 1}}.
\end{align*}
Since $N_k^{n - 1} H_k^{-(r - 2)} \ll N_k^{n - 1 - \frac{r - 2}{2}} < 1$, we have $\bigl(N_k^{1 - n} H_k^{r - 2}\bigr)^{\frac{\nu}{r - 1}} \ll N_k^{1 - n} H_k^{r - 2}$, whence, as $H_k \gg N^{\frac{1}{2n}}$,
\begin{equation}\label{eq:27}
R_{n,r}(N, H) \ll \frac{H^{r - 1}}{N^{r - \frac{r}{n}}} N^{-\frac{1}{3n}}.
\end{equation}

Set
\begin{equation}\label{eq:28}
Q = \LL^{B}, \qquad B = \max\bigl(D_n(A + 1),\; n A + 2n\bigr).
\end{equation}
By Dirichlet's theorem, every $\alpha \in [-\varkappa, 1 - \varkappa)$ can be written in the form~\eqref{eq:10}. Let $\mathfrak{M}$ denote the set of those $\alpha$ with $q \leqslant Q$, and let $\mathfrak{m}$ denote the remaining $\alpha$. Partition $\mathfrak{M}$ into two disjoint sets:
\begin{align*}
\mathfrak{M}_1 &= \left\{\alpha \in \mathfrak{M} : \left|\alpha - \frac{a}{q}\right| \leqslant \eta_q\right\}, \qquad \eta_q = \frac{1}{2nq N_r^{n-1}}, \\
\mathfrak{M}_2 &= \left\{\alpha \in \mathfrak{M} : \eta_q < \left|\alpha - \frac{a}{q}\right| \leqslant \frac{1}{q\tau}\right\}.
\end{align*}
Denoting the corresponding integrals by $J(\mathfrak{M}_1)$, $J(\mathfrak{M}_2)$, and $J(\mathfrak{m})$, we obtain from~\eqref{eq:26} and~\eqref{eq:27} that
\begin{equation}\label{eq:30}
J_{n,r}(N, H) = J(\mathfrak{M}_1) + J(\mathfrak{M}_2) + J(\mathfrak{m}) + O\left(\frac{H^{r - 1}}{N^{r - \frac{r}{n}}} N^{-\frac{1}{3n}}\right).
\end{equation}

\subsection{Evaluation of the integral \texorpdfstring{$J(\mathfrak{M}_1)$}{J(M\_1)}}

By definition,
\begin{equation}\label{eq:31}
J(\mathfrak{M}_1) = \sum_{q \leqslant Q} \sum_{\substack{a=0 \\ (a,q)=1}}^{q-1} \int\limits_{|\lambda| \leqslant \eta_q} \prod_{k=1}^{r} T_n\left(\frac{a}{q} + \lambda; N_k, H_k\right) e\left(-\left(\frac{a}{q} + \lambda\right)N\right) d\lambda.
\end{equation}
From~\eqref{eq:22}, \eqref{eq:24}, and~\eqref{eq:25}, for sufficiently large $N$ we find
\begin{equation}\label{eq:32}
\tau = 2(n - 1)n N_1^{n-2} H_1 = \frac{4(n - 1)H}{\mu_1^{\frac{1}{n}} N^{\frac{1}{n}}}\left(1 + O\left(\frac{H}{N}\right)\right) \geqslant 2(n - 1)n N_k^{n-2} H_k,
\end{equation}
and moreover $\tau \leqslant C_0 N_k^{n-2} H_k$ holds for sufficiently large $N$ with a constant $C_0$ depending only on $n$ and $\mu_r / \mu_1$, while $N_r \geqslant N_k$ implies $|\lambda| \leqslant \eta_q \leqslant (2nq N_k^{n-1})^{-1}$. Hence, by Corollary~\ref{cor:4} of Theorem~\ref{thm:5}, for $k = 1, \dots, r$ and any small $\varepsilon_1 > 0$,
\[
T_n\left(\frac{a}{q} + \lambda; N_k, H_k\right) = \frac{H_k S(a, q)}{q}\gamma(\lambda; N_k, H_k) + O\left(q^{\frac{1}{2} + \varepsilon_1}\right).
\]
Multiplying these relations over $k = 1, \dots, r$, applying Lemma~\ref{lem:2}, and substituting the result into~\eqref{eq:31}, we obtain
\begin{align}
J(\mathfrak{M}_1) &= \left(\prod_{i=1}^{r} H_i\right) \sum_{q \leqslant Q} \mathscr{A}(r, q) \sum_{\substack{a=0 \\ (a,q)=1}}^{q-1} \frac{S^r(a, q)}{q^r} e\left(-\frac{aN}{q}\right) + R_1(\mathfrak{M}_1) + R_2(\mathfrak{M}_1), \label{eq:33} \\
\mathscr{A}(r, q) &= \int\limits_{|\lambda| \leqslant \eta_q} \prod_{k=1}^{r} \gamma(\lambda; N_k, H_k)\, e(-\lambda N)\,d\lambda, \nonumber \\
R_1(\mathfrak{M}_1) &\ll \sum_{\nu=1}^{r-1} \sum_{q \leqslant Q} q^{\sigma(\nu)} \sum_{1 \leqslant i_1 < \dots < i_\nu \leqslant r} \int\limits_{|\lambda| \leqslant \eta_q} \prod_{k=1}^{\nu} H_{i_k} |\gamma(\lambda; N_{i_k}, H_{i_k})|\,d\lambda, \label{eq:34} \\
\sigma(\nu) &= \left(\frac{1}{2} + \varepsilon_1\right)r + 1 - \left(\frac{1}{2} + \frac{1}{n} + \varepsilon_1\right)\nu, \qquad
R_2(\mathfrak{M}_1) \ll \frac{1}{N_r^{n-1}} \sum_{q \leqslant Q} \varphi(q) q^{\frac{r}{2} - 1 + r\varepsilon_1}. \nonumber
\end{align}

\subsection{Estimation of \texorpdfstring{$R_2(\mathfrak{M}_1)$}{R\_2(M\_1)} and \texorpdfstring{$R_1(\mathfrak{M}_1)$}{R\_1(M\_1)}}

By the definition of $R_2(\mathfrak{M}_1)$ and formulas~\eqref{eq:24}, \eqref{eq:25}, for $Q = \LL^{B}$ and $H_r \gg N^{\frac{1}{2n}}$ we find
\begin{equation}\label{eq:35}
R_2(\mathfrak{M}_1) \ll N_r^{1 - n} Q^{\frac{r}{2} + 1 + r\varepsilon_1}
\asymp \frac{H^{r - 1}}{N^{r - \frac{r}{n}}} \cdot \frac{Q^{\frac{r}{2} + 1 + r\varepsilon_1}}{H_r^{r - 1}}
\ll \frac{H^{r - 1}}{N^{r - \frac{r}{n}}} N^{-\frac{1}{4}}.
\end{equation}

For the integral $\gamma(\lambda; N_k, H_k)$, set $f_k(u) = \lambda\bigl(N_k - \frac{H_k}{2} + H_k u\bigr)^n$. For $|u| \leqslant 0.5$ and sufficiently large $N$, the derivative $f_k'(u)$ is monotone and satisfies $|f_k'(u)| \geqslant |\lambda| H$. By Lemma~\ref{lem:3} and the trivial bound $|\gamma(\lambda; N_k, H_k)| \leqslant 1$, we obtain
\begin{equation}\label{eq:36}
|\gamma(\lambda; N_k, H_k)| \ll \min\left(1, \frac{1}{|\lambda| H}\right).
\end{equation}
Substituting~\eqref{eq:36} into~\eqref{eq:34} and using the estimate $\int_{|\lambda| \leqslant \eta_q} \min\bigl(1, (|\lambda| H)^{-\nu}\bigr)\,d\lambda \ll \LL H^{-1}$ ($1 \leqslant \nu \leqslant r - 1$) together with $H_r^{\nu - r} \leqslant H_r^{-1} \ll N^{-\frac{1}{2n}}$ and $Q = \LL^{B}$, we get
\[
R_1(\mathfrak{M}_1) \ll \frac{H^{r - 1}}{N^{r - \frac{r}{n}}} \LL \sum_{\nu=1}^{r-1} H_r^{\nu - r} \sum_{q \leqslant Q} q^{\sigma(\nu)} \ll \frac{H^{r - 1}}{N^{r - \frac{r}{n}}} N^{-\frac{1}{3n}}.
\]

\subsection{Evaluation of the integral \texorpdfstring{$\mathscr{A}(r, q)$}{A(r, q)}}

Set $\eta = \LL^{A_0} (2n H_r N_r^{n-1})^{-1}$, where $A_0 = \frac{A}{r - 1} + 1$, so that $\eta \leqslant \eta_q$ for all $q \leqslant Q$ and $\eta H \asymp \LL^{A_0}$. Split $\mathscr{A}(r, q) = \mathscr{A}_1(r, q) + \mathscr{A}_2(r, q)$ at $|\lambda| = \eta$. By~\eqref{eq:36},
\begin{equation}\label{eq:39}
|\mathscr{A}_2(r, q)| \leqslant 2 \int_{\eta}^{\eta_q} \prod_{k=1}^{r} |\gamma(\lambda; N_k, H_k)|\,d\lambda
\ll \frac{1}{H(\eta H)^{r - 1}} \ll \frac{1}{H \LL^{A}}.
\end{equation}

In $\mathscr{A}_1(r, q)$, we make the substitution $u^n = \mu_k N + H w$ ($w \in [-1, 1]$) in each factor $H_k \gamma(\lambda; N_k, H_k) = \int_{N_k - H_k}^{N_k} e(\lambda u^n)\,du$, multiply over $k = 1, \dots, r$ using $\mu_1 + \dots + \mu_r = 1$, and set $\lambda H = t$:
\begin{align*}
\left(\prod_{i=1}^{r} H_i\right) \mathscr{A}_1(r, q)
&= \frac{H^{r - 1}}{n^r N^{r - \frac{r}{n}}} \left(\prod_{k=1}^{r} \mu_k^{-1 + \frac{1}{n}}\right) \\
&\quad \times \int_{|t| \leqslant \eta H} \left(\prod_{k=1}^{r} \int_{-1}^{1} \left(1 + \frac{H}{\mu_k N} w_k\right)^{\frac{1}{n} - 1} e(t w_k)\,dw_k\right) dt.
\end{align*}
Integrating by parts in $w_k$, we see that each inner integral is $O(\min(1, |t|^{-1}))$, so extending $|t| \leqslant \eta H$ to $(-\infty, \infty)$ introduces an error of $O((\eta H)^{1 - r}) = O(\LL^{-A})$. By the Fourier inversion formula, the resulting integral equals
\[
I(N, H) = \int\limits_{\substack{w_1 + \dots + w_r = 0 \\ |w_1|, \dots, |w_r| \leqslant 1}} \prod_{k=1}^{r} \left(1 + \frac{H}{\mu_k N} w_k\right)^{\frac{1}{n} - 1} dw_1 \cdots dw_{r-1}.
\]
Expanding each factor by Taylor's formula up to order $H^4/N^4$ (with $c_1 = \frac{1}{n} - 1$ and $c_2 = \frac{1}{2}(\frac{1}{n} - 1)(\frac{1}{n} - 2)$) and using the symmetry of the domain of integration under $\mathbf{w} \mapsto -\mathbf{w}$, which annihilates odd powers of $H/N$, we obtain via Lemma~\ref{lem:4}
\begin{equation}\label{eq:40}
\begin{aligned}
\left(\prod_{i=1}^{r} H_i\right) \mathscr{A}(r, q)
&= \frac{2^r H^{r - 1}}{n^r N^{r - \frac{r}{n}}} \left(\prod_{k=1}^{r} \mu_k^{-1 + \frac{1}{n}}\right)
\left(\gamma(r) + \gamma_2(n, r)\frac{H^2}{N^2}\right) \\
&\quad + O\left(\frac{H^{r - 1}}{N^{r - \frac{r}{n}}}\left(\frac{1}{\LL^{A}} + \frac{H^4}{N^4}\right)\right),
\end{aligned}
\end{equation}
where (in view of the identity $c_2 - \frac{1}{2} c_1^2 = \frac{1}{2}\bigl(1 - \frac{1}{n}\bigr) > 0$)
\begin{align*}
\gamma_2(n, r) &= \frac{1}{2^r} \int\limits_{\substack{w_1 + \dots + w_r = 0 \\ |w_1|, \dots, |w_r| \leqslant 1}} \left(c_2 \sum_{k=1}^{r} \frac{w_k^2}{\mu_k^2} + c_1^2 \sum_{1 \leqslant i < j \leqslant r} \frac{w_i w_j}{\mu_i \mu_j}\right) dw_1 \cdots dw_{r-1} \\
&= \frac{1}{2^{r + 1}} \int\limits_{\substack{w_1 + \dots + w_r = 0 \\ |w_1|, \dots, |w_r| \leqslant 1}} \left(\left(1 - \frac{1}{n}\right)\sum_{k=1}^{r}\frac{w_k^2}{\mu_k^2} + \left(1 - \frac{1}{n}\right)^2\left(\sum_{k=1}^{r}\frac{w_k}{\mu_k}\right)^2\right) dw_1 \cdots dw_{r-1} > 0.
\end{align*}
(Replacing the binomial expansion up to $O(H^4/N^4)$ by its expansion to an arbitrary fixed order $2K - 1$ yields in the same way a full asymptotic expansion with remainder $O(\LL^{-A} + (H/N)^{2K})$.)

\subsection{Asymptotic formula for \texorpdfstring{$J(\mathfrak{M}_1)$}{J(M\_1)} and estimates for \texorpdfstring{$J(\mathfrak{M}_2)$}{J(M\_2)} and \texorpdfstring{$J(\mathfrak{m})$}{J(m)}}

Replacing the sum over $q \leqslant Q$ in~\eqref{eq:33} by the singular series $\mathfrak{S}(N)$ (which is bounded below by a positive constant for $r \geqslant 4n$ by Theorem~4.6 of~\cite{Vaughan-1985} and satisfies $\mathfrak{S}(N) \ll 1$ by Lemma~\ref{lem:2}) introduces, by Lemma~\ref{lem:2}, an error of $O(Q^{2 - \frac{r}{n}}) = O(\LL^{-A})$ in view of the choice $B \geqslant nA + 2n$ in~\eqref{eq:28}. Substituting~\eqref{eq:35}, the bound for $R_1(\mathfrak{M}_1)$, and~\eqref{eq:40} into~\eqref{eq:33}, we obtain
\begin{equation}\label{eq:41}
J(\mathfrak{M}_1) = \frac{2^r}{n^r} \left(\prod_{k=1}^{r} \mu_k^{-1 + \frac{1}{n}}\right) \mathfrak{S}(N) \frac{H^{r - 1}}{N^{r - \frac{r}{n}}}
\left(\gamma(r) + \gamma_2(n, r)\frac{H^2}{N^2}\right)
+ O\left(\frac{H^{r - 1}}{N^{r - \frac{r}{n}}}\left(\frac{1}{\LL^{A}} + \frac{H^4}{N^4}\right)\right).
\end{equation}

For each $\mathcal{E} \in \{\mathfrak{M}_2, \mathfrak{m}\}$, choosing an index $\nu$ at which $\max_k \sup_{\alpha \in \mathcal{E}} |T_n(\alpha; N_k, H_k)|$ is attained and applying the arithmetic--geometric mean inequality together with part~1) of Theorem~\ref{thm:3} (since $r - 1 \geqslant n(n+1) + 2$), we find
\begin{equation}\label{eq:42}
|J(\mathcal{E})| \ll \frac{H^{r - 1}}{N^{r - \frac{r}{n}}} \cdot \frac{1}{H_\nu} \sup_{\alpha \in \mathcal{E}} |T_n(\alpha; N_\nu, H_\nu)|.
\end{equation}

On $\mathfrak{M}_2$, when $\eta_q < |\lambda| \leqslant (2nq N_\nu^{n-1})^{-1}$, Corollary~\ref{cor:4} and~\eqref{eq:36} give $|T_n(\alpha; N_\nu, H_\nu)| \ll q^{1 - \frac{1}{n}} \leqslant Q^{1 - \frac{1}{n}} \ll H_\nu \LL^{-A}$. When $(2nq N_\nu^{n-1})^{-1} < |\lambda| \leqslant (q\tau)^{-1}$, Corollary~\ref{cor:5} and the elementary inequality $\min(U, V) \leqslant U^{1 - \frac{2}{n}} V^{\frac{2}{n}}$ give
\begin{align*}
|T_n(\alpha; N_\nu, H_\nu)| &\ll Q^{1 - \frac{1}{n}}\ln(2Q) + \left(H_\nu q^{-\frac{1}{n}}\right)^{1 - \frac{2}{n}} \left(N_\nu^{\frac{1}{2}} q^{\frac{1}{2} - \frac{1}{n}}\right)^{\frac{2}{n}} \\
&= Q^{1 - \frac{1}{n}}\ln(2Q) + H_\nu \left(\frac{N_\nu^{\frac{1}{2}}}{H_\nu}\right)^{\frac{2}{n}}
\ll H_\nu \LL^{-A},
\end{align*}
since $H_\nu \asymp H N^{\frac{1}{n} - 1} \gg N_\nu^{\frac{1}{2}} \LL^{\frac{nA}{2}}$. Substituting into~\eqref{eq:42} yields $J(\mathfrak{M}_2) \ll \frac{H^{r - 1}}{N^{r - r/n}} \LL^{-A}$.

On $\mathfrak{m}$, by~\eqref{eq:32} and the choice $Q = \LL^{B}$ in~\eqref{eq:28}, Corollary~\ref{cor:2} of Theorem~\ref{thm:4} gives $\sup_{\alpha \in \mathfrak{m}} |T_n(\alpha; N_\nu, H_\nu)| \ll H_\nu \LL^{-A}$, whence~\eqref{eq:42} yields $J(\mathfrak{m}) \ll \frac{H^{r - 1}}{N^{r - r/n}} \LL^{-A}$. Together with~\eqref{eq:30} and~\eqref{eq:41}, this completes the proof of Theorem~\ref{thm:1}.

\section{Proof of Theorem~\ref{thm:2}}

We retain all notation of Section~\ref{sec:5}, setting $Q = H_r^{\delta}$ ($0 < \delta \leqslant \frac{1}{4}$) and $\eta = H_r^{\delta/2}\allowbreak(2n H_r N_r^{n-1})^{-1}$, so that $\eta \leqslant \eta_q$ for all $q \leqslant Q$ and $\eta H \asymp H_r^{\delta/2}$.

\subsection{Proof of part~1)}

Let $n \geqslant 3$, $r \geqslant n(n+1) + 1$, $0 < \varepsilon < \frac{1}{2n}$, $N^{1 - \frac{1}{2n} + \varepsilon} \leqslant H \leqslant N\LL^{-1}$, and $\delta = \frac{\varepsilon}{4}$ (so $0 < \delta < \frac{1}{24}$). Applying part~1) of Theorem~\ref{thm:3} with $r - 1 \geqslant n(n+1)$ (using~\eqref{eq:5} for $r = n(n+1) + 1$, a trivial bound on one factor for $r = n(n+1) + 2$, and~\eqref{eq:6} for $r \geqslant n(n+1) + 3$), we obtain $R_{n,r}(N, H) \ll \frac{H^{r - 1}}{N^{r - r/n}} N^{-\frac{1}{3n}}$.

On $\mathfrak{M}_1$, for $Q = H_r^{\delta}$ and sufficiently small $\varepsilon_1$, formula~\eqref{eq:35} gives $Q^{\frac{r}{2} + 1 + r\varepsilon_1} H_r^{-(r - 1)} \ll H_r^{-1}$ for $R_2(\mathfrak{M}_1)$, while in $R_1(\mathfrak{M}_1)$ we have $\sigma(r - 1) + 1 = \frac{5}{2} - \frac{r - 1}{n} + \varepsilon_1 < 0$ for $\nu = r - 1$ (since $r \geqslant n(n + 1) + 1 > 4n$) and $\delta(\sigma(\nu) + 1) \leqslant \frac{3}{2}\delta(r - \nu) < \frac{1}{2}(r - \nu)$ for $1 \leqslant \nu \leqslant r - 2$; hence, using $\sum_{q \leqslant Q} q^{\sigma(\nu)} \ll (1 + Q^{\sigma(\nu) + 1})\ln(2Q)$, we again obtain a saving of $O(N^{-\frac{1}{3n}})$. Combined with~\eqref{eq:39} (which gives $H_r^{-\frac{\delta(r - 1)}{2}} \ll N^{-\frac{\varepsilon}{4}}$) and the tail of the singular series $O(Q^{2 - \frac{r}{n}}) = O(N^{-\frac{\varepsilon}{12}})$, this leads to formula~\eqref{eq:41} with $\LL^{-A}$ replaced by $N^{-\delta_0}$, where $\delta_0 = \frac{\varepsilon}{16 n^2(n - 1)}$.

For $J(\mathfrak{M}_2)$ and $J(\mathfrak{m})$, arguing as in~\eqref{eq:42} via part~1) of Theorem~\ref{thm:3}, we find
\begin{equation}\label{eq:46}
|J(\mathcal{E})| \ll \frac{H^{r - 1}}{N^{r - \frac{r}{n}}} \cdot \frac{H_\nu^{\varepsilon_1}}{H_\nu} \sup_{\alpha \in \mathcal{E}} |T_n(\alpha; N_\nu, H_\nu)| \qquad (\mathcal{E} \in \{\mathfrak{M}_2, \mathfrak{m}\}).
\end{equation}
On $\mathfrak{M}_2$, Corollaries~\ref{cor:4} and~\ref{cor:5} give $|T_n(\alpha; N_\nu, H_\nu)| \ll Q^{1 - \frac{1}{n}}\ln(2Q) + N_\nu^{\frac{1}{2}} Q^{\frac{1}{2} - \frac{1}{n}}$, whence for $H_\nu \gg N_\nu^{\frac{1}{2}} N^{\varepsilon}$, $\delta = \frac{\varepsilon}{4}$, and small $\varepsilon_1$ we obtain $H_\nu^{\varepsilon_1 - 1}|T_n(\alpha; N_\nu, H_\nu)| \ll N^{-\frac{\varepsilon}{2}}$. On $\mathfrak{m}$, Corollary~\ref{cor:3} of Theorem~\ref{thm:4} with $\varepsilon_1 = \frac{1}{4}\delta\sigma_n$ yields
\[
H_\nu^{\varepsilon_1 - 1} \sup_{\alpha \in \mathfrak{m}} |T_n(\alpha; N_\nu, H_\nu)| \ll H_\nu^{-\frac{1}{2}\delta\sigma_n} \ll N^{-\frac{\delta\sigma_n}{4n}} = N^{-\delta_0},
\]
where $\delta_0 = \frac{\varepsilon}{16 n^2(n - 1)}$. This completes the proof of part~1).

\subsection{Proof of part~2)}

Let $n \geqslant 3$, $r_*(n) \leqslant r \leqslant n(n+1)$, $0 < \varepsilon < \theta_*(n, r)$, and $N^{1 - \theta_*(n, r) + \varepsilon} \leqslant H \leqslant N\LL^{-1}$. From~\eqref{eq:24}, \eqref{eq:25}, and~\eqref{eq:theta-star}, it follows that for all $k = 1, \dots, r$,
\[
H_k \asymp H N^{\frac{1}{n} - 1} \geqslant N^{\frac{1 - n\theta_*(n, r) + n\varepsilon}{n}} \asymp N_k^{\theta_{n, r} + n\varepsilon},
\]
where $\theta_{n, r} \geqslant 1 - \frac{1}{n} \geqslant \frac{2}{3}$, so for sufficiently large $N$ we have $H_k \geqslant N_k^{\theta_{n, r} + \frac{n}{2}\varepsilon}$ for all $k = 1, \dots, r$. Set $Q_1 = c_{n, \boldsymbol{\mu}} H_r$ (with a sufficiently small constant $c_{n, \boldsymbol{\mu}} > 0$ so that $Q_1 \leqslant c_n H_k$ for all $k = 1, \dots, r$), $Q = H_r^{\rho}$, and $\eta = H_r^{\rho/2}(2n H_r N_r^{n-1})^{-1}$ with $\rho = \frac{1}{2r}$ (so $\eta \leqslant \eta_q$ for all $q \leqslant Q$ and $\eta H \asymp H_r^{\rho/2}$).

For the remainder $R_{n, r}(N, H)$ in~\eqref{eq:26}, the arithmetic--geometric mean inequality, H\"older's inequality, and estimate~\eqref{eq:6b} of part~2) of Theorem~\ref{thm:3} yield
\begin{align*}
\int_0^1 |T_n(\alpha; N_k, H_k)|^{\nu}\,d\alpha
&\leqslant \left(\int_0^1 |T_n(\alpha; N_k, H_k)|^{r}\,d\alpha\right)^{\frac{\nu}{r}} \\
&\ll N_k^{1 - n} H_k^{r - 1} \bigl(N_k^{n - 1} H_k^{-(r - 1)}\bigr)^{\frac{1}{r}}
\ll \frac{H^{r - 1}}{N^{r - \frac{r}{n}}} N^{-\frac{n - 1}{n r}},
\end{align*}
since $H_k \gg N_k^{1 - \frac{1}{n}}$ and $r \geqslant r_*(n) > 2n$.

On the central part $\mathfrak{M}_1(Q)$ of the major arcs, for $Q = H_r^{\frac{1}{2r}}$ and $r \geqslant r_*(n) \geqslant \max(9, 2n + 1, \Gamma^*(n))$ we have $\frac{1}{2r}(\sigma(\nu) + 1) < \frac{1}{2}$ for all $1 \leqslant \nu \leqslant r - 1$; hence, in view of $\sum_{q \leqslant Q} q^{\sigma(\nu)} \ll (1 + Q^{\sigma(\nu) + 1})\ln(2Q)$, the estimates for $R_1(\mathfrak{M}_1)$ and $R_2(\mathfrak{M}_1)$ remain valid, while $r \geqslant \max(2n + 1, \Gamma^*(n))$ guarantees $\mathfrak{S}(N) \gg 1$ (see~\cite{Vaughan-1985}, Chapter~4). Consequently, $J(\mathfrak{M}_1(Q))$ satisfies formula~\eqref{eq:41} with $\LL^{-A}$ replaced by $N^{-\delta_1}$.

On the complement $\mathfrak{M}_1(Q_1) \setminus \mathfrak{M}_1(Q)$, the arithmetic--geometric mean inequality, Corollary~\ref{cor:4}, and the convergence of $\sum_{Q < q \leqslant Q_1} q^{1 - \frac{r}{n}} \ll Q^{2 - \frac{r}{n}}$ (as $r > 2n$), together with the error estimate for sufficiently small $\varepsilon_1$ ($0 < \varepsilon_1 < \frac{1}{2} - \frac{2}{r}$), give $O\bigl(\frac{H^{r - 1}}{N^{r - r/n}}(Q^{2 - \frac{r}{n}} + H_r^{2 - \frac{r}{2} + r\varepsilon_1})\bigr) = O\bigl(\frac{H^{r - 1}}{N^{r - r/n}} N^{-\delta_2}\bigr)$. To estimate the integrals over $\mathfrak{M}_2(Q_1)$ and $\mathfrak{m}(Q_1, \tau)$, we apply the arithmetic--geometric mean inequality:
\[
|J(\mathfrak{M}_2(Q_1))| + |J(\mathfrak{m}(Q_1, \tau))|
\leqslant \frac{1}{r} \sum_{k = 1}^{r} \int_{\mathfrak{M}_2(Q_1) \cup \mathfrak{m}(Q_1, \tau)} |T_n(\alpha; N_k, H_k)|^{r}\,d\alpha.
\]
For each $k$, we split the domain of integration into the set $[-\varkappa, 1 - \varkappa) \setminus \mathfrak{M}_1^{(k)}(Q_1)$, where $\mathfrak{M}_1^{(k)}(Q_1) = \{\alpha \in \mathfrak{M}(Q_1, \tau) : |\alpha - a/q| \leqslant (2nq N_k^{n - 1})^{-1}\}$, and the transitional region $\mathfrak{M}_1^{(k)}(Q_1) \setminus \mathfrak{M}_1(Q_1)$ (which is empty for $k = r$). On the first set, estimate~\eqref{eq:6c} of part~2) of Theorem~\ref{thm:3} (with $\delta = \frac{n}{2}\varepsilon$ and $c_1 H_k \leqslant Q_1 \leqslant c_n H_k$ for a suitable constant $c_1 = c_1(n, \boldsymbol{\mu}) > 0$) yields $O\bigl(\frac{H^{r - 1}}{N^{r - r/n}} N^{-\delta_3}\bigr)$ for some constant $\delta_3 = \delta_3(n, r, \varepsilon) > 0$. In the transitional region $(2nq N_r^{n - 1})^{-1} < |\lambda| \leqslant (2nq N_k^{n - 1})^{-1}$, Corollary~\ref{cor:4} and~\eqref{eq:36} give $|T_n(\alpha; N_k, H_k)| \ll q^{1 - \frac{1}{n}}$, so the integral over this region does not exceed
\[
\sum_{q \leqslant Q_1} \varphi(q) \cdot \frac{q^{r(1 - \frac{1}{n})}}{nq N_k^{n - 1}}
\ll N_k^{1 - n} Q_1^{r(1 - \frac{1}{n}) + 1}
\ll \frac{H^{r - 1}}{N^{r - \frac{r}{n}}} H_k^{2 - \frac{r}{n}}
\ll \frac{H^{r - 1}}{N^{r - \frac{r}{n}}} N^{-\delta_3'}
\]
since $r > 2n$ and $Q_1 \asymp H_k$. Combining the resulting estimates and setting $\delta_0 = \min\bigl(\frac{n - 1}{nr}, \delta_1, \delta_2, \delta_3, \delta_3'\bigr)$ completes the proof of part~2). Theorem~\ref{thm:2} is proved.

\end{document}